\documentclass[11pt]{article}

\usepackage[T1]{fontenc}
\usepackage{amsmath,amssymb,amsthm,thmtools,mathtools}
\usepackage{enumitem}
\usepackage{etoolbox}
\usepackage{tikz}
\usepackage{graphicx,caption,subcaption}
\usepackage[table]{xcolor}
\usepackage[colorlinks=true,linkcolor=blue!55!black,citecolor=blue!55!black,urlcolor=blue!55!black]{hyperref}
\usepackage[capitalise,noabbrev]{cleveref}
\usepackage{kotex}

\usepackage{latexsym}
\usepackage{cite}
\usepackage[normalem]{ulem}

\usepackage{todonotes}
\usepackage{wasysym}
\usepackage{amsmath,mathtools}
\usepackage{enumitem}
\usepackage{algorithm,algorithmic}
\usepackage{array,booktabs}
\usepackage[table]{xcolor}
\usepackage{tabularx}
\usepackage{tikz,graphicx} 
\usepackage{tcolorbox}
\tcbuselibrary{listings,breakable}
\usepackage{listings}
\usepackage{url,verbatim}
\usepackage{cite} 
\usepackage{longtable,array}
\usepackage{siunitx}

\AtBeginEnvironment{thebibliography}{\setlength{\itemsep}{2pt}}

\newtheorem{theorem}{Theorem}[section]
\newtheorem{lemma}[theorem]{Lemma}

\theoremstyle{definition}

\theoremstyle{remark}

\title{New Computational Bounds for Convex $k$-gons: AI-Assisted Search and Flag Algebras}
\author{Ilkyoo Choi\thanks{Department of Mathematics, Hankuk University of Foreign Studies, Yongin-si, Gyeonggi-do, Republic of Korea.
 E-mail: \texttt {ilkyoo@hufs.ac.kr},
  Discrete Mathematics Group, Institute for Basic Science (IBS), Daejeon, Republic of Korea, and Center for AI and Natural Sciences, Korea Institute for Advanced Study (KIAS), Seoul, Republic of Korea.
Supported by the Hankuk University of Foreign Studies Research Fund, the National Research Foundation of Korea (NRF) grant funded by the Korea government (MSIT) (RS-2025-23324220), Institute for Basic Science (IBS-R029-C1), and the Korea Institute for Advanced Study (KIAS) grant funded by the Korea government.
}
\and
Bernard Lidick\'y\thanks{Department of Mathematics, Iowa State University, USA.  E-mail: \texttt {lidicky@iastate.edu}, 
Research of this author was partially supported by NSF FRG DMS-2152490 and DMS-2554129, the Simons Foundation TSM-00013439 and Scott Hanna Professorship.
}, 
\and Jeong Han Kim\thanks{School of Computational Sciences, Korea Institute for Advanced Study (KIAS), Republic of Korea. 
 E-mail: \texttt {jhkim@kias.re.kr}, 
 Supported by the Korea Institute for Advanced Study (KIAS) grant funded by the Korea government.} 
\and Weonyoung Joo\thanks{Department of Statistics, EWHA Womans University, Republic of Korea.
 E-mail: \texttt{weonyoungjoo@ewha.ac.kr}, 
Supported by the National Research Foundation of Korea (NRF) grant funded by the Korea government (MSIT) (RS-2024-00334477) and Global - Learning \& Academic research institution for Master's, PhD students, and Postdocs (G-LAMP) Program of the National Research Foundation of Korea (NRF) grant funded by the Ministry of Education (RS-2025-25442252).}
}

\definecolor{clusterblue}{RGB}{26,82,125}
\definecolor{clusterred}{RGB}{160,60,30}
\definecolor{centrered}{RGB}{192,57,43}
\definecolor{sectoryellow}{RGB}{242,201,76}

\newcommand{\rcn}{\overline{\mathrm{cr}}}
\newcommand{\ES}{\mathrm{ES}}
\newcommand{\veca}{a^T}

\newcommand{\mcO}{\mathcal{O}}
\newcommand{\mcF}{\mathcal{F}}

\newcommand{\CH}{{\operatorname{conv}}}

\newcommand{\posblock}[5]{%
\cellcolor{blue!12}#1 & \cellcolor{blue!12}#2 & \cellcolor{blue!12}#3 & \cellcolor{blue!12}#4 & \cellcolor{blue!12}#5 } 
\newcommand{\negblock}[5]{%
\cellcolor{red!12}#1 & \cellcolor{red!12}#2 & \cellcolor{red!12}#3 & \cellcolor{red!12}#4 & \cellcolor{red!12}#5 } 
\newcommand{\growblock}[5]{%
\cellcolor{green!12}#1 & \cellcolor{green!12}#2 & \cellcolor{green!12}#3 & \cellcolor{green!12}#4 & \cellcolor{green!12}#5 } 
\newcommand{\grayblock}[5]{%
\cellcolor{gray!40}#1 & \cellcolor{gray!40}#2 & \cellcolor{gray!40}#3 & \cellcolor{gray!40}#4 & \cellcolor{gray!40}#5 }

\def\fiveLower{0.062249116}
\def\sixLower{0.0031559129}
\def\sixUpper{0.0043104203}

\begin{document}
\maketitle

\begin{abstract}
Using two computational approaches, \emph{evolutionary AI coding agents} and \emph{flag algebras}, we study the problem of determining the minimum number $\mu_k(n)$ of convex $k$-gons determined by $n$ points in general position in the plane, a problem by Erd\H{o}s and Guy.
For $k=4$, this problem is equivalent to determining the \emph{rectilinear crossing number} of the complete graph $K_n$.
Using the evolutionary AI coding agent \texttt{AlphaEvolve} (and an open-source framework \texttt{OpenEvolve}), we search for explicit point sets with few convex 4-gons. 
Among the 72 undetermined values for $n\leq 100$, we improve the best known upper bounds for 55 values of $n$ and rediscover the best known upper bounds for 11 others. 
To the best of our knowledge, these are the first improvements to these bounds in over a decade. 
For $k\in\{5,6\}$, we use flag algebras to improve the best known asymptotic lower bounds on the minimum proportion of $k$ points in convex position.
Namely, we prove $c_5\geq\fiveLower$ and $c_6\geq\sixLower$ where $c_k=\lim_{n\to\infty}\frac{\mu_k(n)}{\binom{n}{k}}$.
In particular, the new lower bound for $c_6$ is an improvement by more than $72\%$. 
We also give an explicit construction showing $c_6\leq\sixUpper$, improving upon the best known upper bound of $0.005822$.
These results demonstrate the effectiveness of evolutionary AI coding agents and flag algebras  for extremal problems in discrete geometry.
\end{abstract}

\section{Introduction}

A point set on the plane is in \emph{general position} if no three points are collinear. 
A \emph{convex $k$-gon} is a set of $k$ points in convex position. 
Let $\mu_k(n)$ denote the minimum number of convex $k$-gons among all sets of $n$ points in general position on the plane. 
The study of $\mu_k(n)$ was initiated by Erd\H{o}s and Guy~\cite{1973ErGu} in 1973.
Let $r_k(n)=\frac{\mu_k(n)}{{n\choose k}}$, which is the minimum possible proportion of $k$ points that form a convex $k$-gon;
note that necessarily $r_k(n)\leq 1$. 
For a fixed $k$, a standard double counting argument shows that $r_k(n)$ is non-decreasing in $n$, hence $c_k:=\displaystyle\lim_{n\to\infty}r_k(n)$ exists for every $k$. 

The asymptotics of $c_k$ as $k\to\infty$ is known up to a constant factor in the exponent. 
By the celebrated Erd\H{o}s--Szekeres Theorem~\cite{1935ErSz}, for every fixed $k$ there exists an integer $\ES(k)$ such that every  set of at least $\ES(k)$ points in general position contains a convex $k$-gon. 
Thus $r_k(n)>0$ for every $n\ge \ES(k)$, and in particular $c_k>0$. 
In general, 
$ 1/{\ES(k)\choose k}
    \leq c_k
    \leq 2^{-k^2/8+\mcO(k\log k)}$; 
see~\cite{goaoc2018,arXiv2024_MaSu}.
Following a breakthrough by Suk~\cite{2017Suk}, Holmsen, Mojarrad, Pach, and Tardos~\cite{2020HoMoPaTa} proved $\ES(k)\leq 2^{k+\mcO(\sqrt{k\log k})}$.
Together with the upper bound, this implies $\log c_k=-\Theta(k^2)$
as $k\to\infty$.

Determining the exact value of $c_k$ for $k\geq 4$ remains a difficult task. 
(For $k=3$, every three points in general position form a convex $3$-gon, so $\mu_3(n)={n\choose 3}$ and therefore $r_3(n)=c_3=1$.)
The first non-trivial case, $k=4$, has received much attention, and is closely related to Sylvester's Four Point Problem~\cite{1994ScWi,1864Sylvester,1865Sylvester}, a classical problem in geometric probability. 
The following is the best known bounds on $c_4$, by \'Abrego, Cetina, Fern\'andez-Merchant, Lea\~nos and Salazar~\cite{2012AbCeFeLeSa} and Aichholzer, Duque, Fabila-Monroy, Hidalgo-Toscano, and Garci\'a-Quintero~\cite{2020AiDuFaGaHi}:

\begin{theorem}[\cite{2012AbCeFeLeSa,2020AiDuFaGaHi}]
\label{thm:c4}
${0.379972}<{\frac{277}{729}}\leq c_4\leq {\frac{43317371729896}{113858494707069}}<{0.3804491869}$.
\end{theorem}

Note that the lower bound on $c_4$ is approximately $99.87\%$ of the upper bound. 

The case $k=4$ also has an equivalent formulation with a particular parameter in graph drawing. 
The \emph{rectilinear crossing number} $\rcn(K_n)$ of the complete graph $K_n$ on $n$ vertices is the minimum number of edge-crossings in a drawing of $K_n$ on the plane where vertices are in general position and edges are drawn with straight-line segments.
The four vertices of two edges $e_1, e_2$ of such a graph drawing form a convex $4$-gon if and only if $e_1, e_2$ form an edge-crossing. 
Consequently, $\mu_4(n)=\rcn(K_n)$. 
Considerable effort, both computational and theoretical, has been devoted to determining $\rcn(K_n)$ for small values of $n$; see~\cite{web_Aichholzer} for a table of the best known bounds for $n\leq 100$. 
Nevertheless, the exact value of $\rcn(K_n)$ is known only for $n\leq 27$ and $n=30$.

We also study the cases $k=5$ and $k=6$. 
For $k=5$, Subercaseaux, Mackey, Heule, and Martins~\cite{2024SuMaHeMa} conjectured $\mu_5(n)={\lfloor n/2\rfloor\choose 5}+{\lceil n/2\rceil\choose 5}$.
They gave an explicit construction with exactly this many convex 5-gons. 
Using SAT solvers, they confirmed the conjecture for $n\leq 16$, extending earlier results~\cite{2009Aichholzer,2012AiHaVo}.
In particular, the construction implies $c_5\leq \frac{1}{16}=0.0625$.
For $k=6$, Goaoc, Hubard, de Joannis de Verclos, Sereni, and  Volec~\cite{goaoc2018} reported $c_6\leq 0.005822$ as the best upper bound known to them. 
Using flag algebras on order types, they established the following lower bounds on $c_5$ and $c_6$:
\begin{theorem}[\cite{goaoc2018}]
\label{thm:old_flags}
$c_5\geq 0.0608516$
and     
$c_6\geq 0.0018311$.
\end{theorem}

Note that the lower bounds for $c_5$ and $c_6$ were approximately $97.36\%$ and $31.45\%$, respectively, of the corresponding upper bounds.

\subsection{Our Contributions}

Our first contribution is substantial improvements on the known upper bounds on $\mu_4(n)$, or equivalently, the rectilinear crossing number of $K_n$ for a wide range of values of $n$.
We use evolutionary AI coding agents, in particular \texttt{AlphaEvolve}~\cite{AlphaEvolve2025} and an open-source framework \texttt{OpenEvolve}~\cite{openevolve}, 
to search for programs generating explicit point configurations with few convex 4-gons. 
Among the 72 undetermined values of $n\leq 100$, we improve the best known upper bounds for 55 values of $n$ and rediscover the best known upper bounds for 11 other values of $n$.
To the best of our knowledge, these are the first improvements to these bounds in over a decade. 
See \Cref{table:newRCN} for a summary of the final results, and all final point sets for the successful cases are provided in the Supplementary Material. 

Our second contribution concerns the values $c_5$ and $c_6$. 
By pushing the computational limits of flag algebras further, we obtain improved lower bounds for $c_5$ and $c_6$. 

\begin{theorem}\label{thm:flags}
$ c_5 \geq \fiveLower$ and
$ c_6 \geq \sixLower$.
\end{theorem}

For $c_6$, we also give an explicit construction that substantially improves the upper bound on $c_6$.
The construction was discovered with the assistance of Fable 5.1 Extra.

\begin{theorem}\label{thm:sixupper}
$ c_6 \leq \sixUpper$. 
\end{theorem}

These results narrow the gaps substantially. 
The new lower bounds are $99.59\%$ and $73.21\%$ of the corresponding upper bounds for $c_5$ and $c_6$, respectively. 
In particular, the new lower bound for $c_6$ improves the previous lower bound by more than $72.35\%$. 

We review the computational methods in \Cref{sec:methods}.
In Sections~\ref{sec:results_openevolve} and~\ref{sec:results_alphaevolve}, we present our results for convex $4$-gons obtained by \texttt{OpenEvolve} and \texttt{AlphaEvolve}, respectively. 
Results for convex $5$-gons and $6$-gons are in \Cref{sec:flags}.
Supplementary material, including the code required to reproduce our experiments, will be released in a future update.

\section{Preliminaries \& Computational Methods}
\label{sec:methods}

\subsection{Generative Approaches to Mathematical Structure Discovery}

Recent advances in generative artificial intelligence have introduced new computational paradigms for discovering mathematical constructions.
Autoregressive language models based on the Transformer architecture~\cite{vaswani2017attention,brown2020language} generate discrete outputs sequentially through next-token prediction, while diffusion and flow-based models~\cite{ho2020denoising,lipmanflow} generate structured objects by learning transformations between  simple prior distributions and target data distributions.

These generative capabilities have recently been applied to frameworks for the discovery of extremal mathematical structures, including  combinatorial constructions.
\texttt{PatternBoost}~\cite{CEWW2024patternboost} combines a Transformer-based generative model with local search, using high-quality constructions to learn reusable patterns that guide subsequent exploration.
\texttt{Axplorer}~\cite{Axplorer} develops this approach further through improved representations and search procedures for efficient discovery.
In a different direction, \texttt{FlowBoost}~\cite{berczi2026flow} formulates extremal structure discovery as a conditional flow-matching problem and combines generative modeling with reward-guided optimization and local search.
In each of these approaches, the generative model guides the search for extremal constructions directly in the space of mathematical objects.

\subsection{AlphaEvolve: an LLM-based Evolutionary Coding Agent}

A different paradigm is to search for programs that generate extremal mathematical constructions, not  the mathematical objects directly.
In this setting, a large language model (LLM) is combined with evolutionary optimization: candidate programs are iteratively modified and selected based on several evaluation metrics, allowing the search to improve over successive generations rather than relying on one-shot generation.
Thus, the search is performed in the space of algorithms, rather than directly in the space of mathematical objects. 

A representative framework is \texttt{AlphaEvolve}~\cite{AlphaEvolve2025}, an evolutionary coding agent for algorithm discovery and optimization that builds upon the  evolutionary search approach introduced by \texttt{FunSearch}~\cite{FunSearch2023,ellenberg2025generativemodelingmathematicaldiscovery}. 
Given a problem specification, an initial program, and an evaluation function, \texttt{AlphaEvolve} maintains a \emph{program database} of candidate programs and executes the following loop: (1) a \emph{prompt sampler} who selects a promising program from the database and creates a prompt that includes the problem specification and the selected program that is sent to (2) (an ensemble of) LLMs who produce a new candidate program through code modifications. 
Then (3) a pool of \emph{evaluators} executes and scores the new program via various metrics, including the given evaluation function, and (4) high-performing programs are added to the database for subsequent iterations. 
This loop enables \texttt{AlphaEvolve} to iteratively improve the programs, both the underlying algorithms and implementations. 
\texttt{OpenEvolve}~\cite{openevolve} is an early open-source framework inspired by \texttt{AlphaEvolve}. 

The \emph{program-centric nature} of this approach is particularly useful for mathematical construction problems. 
A program outputting an extremal construction may encode structural principles that extend beyond a single example and can be utilized to produce an entire family of extremal constructions; 
this reveals the algorithmic regularities that are less apparent from isolated constructions. 
Moreover, distinct programs producing (near-)optimal constructions may expose different structures or construction strategies, providing additional information from which mathematical patterns and conjecture can be formulated. 

The strength of LLM-guided evolutionary coding agents, in particular \texttt{AlphaEvolve}, for mathematical discovery has been recently demonstrated in~\cite{georgiev2025mathematicalexplorationdiscoveryscale}, which considers 67 problems in analysis, combinatorics, geometry, and number theory. 
See also~\cite{ellenberg2026bruhatintervalslargehypercubes,dupont2026improvingmatrixmultiplicationexponent,nagda2026reinforced,bérczi2026evolvinglocalcorrectionsglobal, bérczi2026evolvingrankingfunctionscanonical, tao2025sumdifferenceexponentsboundedlyslopes, tao2025newnikodymsetconstructions,  noel2026optimalnearoptimalconstructionsbootstrap} for further applications to a wide range of challenging problems in mathematics.

\subsection{Flag Algebras}

The flag algebra method, introduced by Razborov~\cite{Razborov}, is a theoretical framework for proving asymptotic results in extremal combinatorics with sums-of-squares; 
in practice, this leads to semidefinite programs that can be solved numerically using efficient solvers such as CSDP~\cite{Borchers1999} or MOSEK~\cite{mosek}.
The method has been applied to  problems on graphs~\cite{Balogh2024, bodnar2026inducibility,chen2026alternating6cyclese}, hypergraphs~\cite{bodnar2025turandensityshorttight,bodnar2025turandensitytight5cycle,Balogh2022,lidicky2024hypergraphturandensitiestight}, oriented graphs~\cite{Boyk2022,Choi2020}, crossing numbers~\cite{Gethner2016,MR3982073, Balogh2023, NorinZwols}, and several other settings~\cite{davey2026localflagalgebras,Yuster2025,Kiem2026}.

We briefly review the main idea of flag algebras using the language of graphs. 
 
Given graphs $H$ and $G$, let $p(H,G)$ denote the \emph{density}  of $H$ in $G$, that is, the probability that a uniformly chosen subset of $|V(H)|$ vertices of $G$ induces a copy of $H$. 
Thus, extremal problems can be formulated in terms of constraints on densities of small graphs. 
For example, Mantel's Theorem~\cite{1907Mantel} states that every $n$-vertex triangle-free graph has at most $\frac{n^2}{4}$ edges; flag algebras view the statement as maximizing the edge density subject to triangle density $0$. 

The flag algebra framework captures asymptotic relations among such densities by sending the number $n$ of vertices (of the host graph) to infinity and working with the limits of the densities.
In particular, products of densities of small graphs can be expressed asymptotically as linear combinations of densities of larger graphs.
Let $F_1,F_2$, and $G_n$ be graphs on $k_1,k_2$, and $n$, respectively, vertices, and let $\mcF_\ell$ denote the set of all graphs on $\ell$ vertices, up to isomorphism.
Razborov proved that
\[
p(F_1,G_n) \cdot p(F_2,G_n) = \sum_{H \in \mcF_{k_1+k_2}}p(F_1, F_2; H) \cdot p(H,G_n) + \mcO\left(\frac1n\right),
\] 
where $p(F_1, F_2; H)$ is the probability that a subset $X\subseteq V(H)$ of size $k_1$ chosen uniformly at random induces a graph isomorphic to $F_1$ and the subgraph induced by $V(H)\setminus X$ is isomorphic to $F_2$.
The error term exists because the copies of $F_1$ and $F_2$ sampled independently on the left-hand side may overlap.
The probability of an overlap is $\mcO\left(\frac1n\right)$, which tends to 0 as $n\to\infty$.
This theory is closely related to the concept of graphons, see~\cite{Lovsz2006}.

Densities of small graphs must also satisfy linear identities coming from elementary counting arguments.
For example, the densities of an edge and a non-edge must sum to $1$.
The main ingredient of flag algebras is that suitable quadratic forms in densities of partially labeled graphs, also known as \emph{flags}, are non-negative. 
After expanding and averaging these quadratic forms, one obtains linear inequalities among densities of slightly larger but still small graphs. 
The coefficients of these inequalities can be optimized using semidefinite programming. 
In this way, flag algebras  provide a systematic framework for combining many averaging and Cauchy--Schwarz-type inequalities simultaneously.

In a typical application of flag algebras, for some fixed size $\ell$, the objective and relevant constraints, such as the squares, are expressed as linear combinations of densities of graphs on $\ell$ vertices.
Increasing $\ell$ usually allows more information and more  constraints to be incorporated, so tends to strengthen the resulting bound. 
On the other hand, limited computational resources are usually the main bottleneck, as the computational requirements grow rapidly with the number of non-isomorphic graphs on $\ell$ vertices.
Consequently, increasing $\ell$ by even $1$ causes a substantial increase in both the number of variables and the size of the associated semidefinite programs.

The formal introduction of flag algebras is beyond the scope of this paper. 
We refer the interested readers to~\cite{Razborov} for a formal introduction to flag algebras and to~\cite{goaoc2018} for more details on applying flag algebras to order types. 

\section{Convex 4-gons \&  Rectilinear Crossing Numbers with OpenEvolve}\label{sec:results_openevolve}

We initially used \texttt{OpenEvolve}, an evolutionary code optimization framework, for the convex $4$-gon problem by treating the point set construction algorithm itself as the object of optimization. 
Recall that minimizing the number of convex $4$-gons determined by $n$ points in general position on the plane is equivalent to determining the rectilinear crossing number $\rcn(K_n)$. 
We investigated several unresolved cases of $\rcn(K_n)$ for $n\leq 50$.

We ran the evolutionary process for 100000 iterations for each value of $n$.
We used a single \texttt{gpt-oss-20b}~\cite{openai2025gptoss120bgptoss20bmodel} as the underlying LLM, served using vLLM~\cite{kwon2023efficient} on a machine equipped with two Intel Xeon Platinum 8592+ CPUs and four NVIDIA RTX 3090 24GB GPUs. 
The problem description prompt, initial construction, evaluator code, and experimental results are described below. 
Detailed configurations of the LLM and \texttt{OpenEvolve}, shared across all values of $n$ are given in Appendix~\ref{appx:openevolve} and the Supplementary Material.

\subsection{Prompt \& Initial Program} 
\label{subsec:prompt_initial_program}

We provided \texttt{OpenEvolve} with a handcrafted prompt specifying the objective and constraints of the evolutionary search. 
The prompt instructs the LLM to improve an initial program, which  constructs a point set of $n$ points in the unit square, into a better program whose output has fewer convex $4$-gons.  
The prompt also specifies the required program signature and encourages the LLM to modify the underlying construction strategy.
The prompt used in all our experiments is as follows.

\begin{tcblisting}{
    listing only,
    breakable,
    listing options={
       basicstyle=\ttfamily\footnotesize,
        breaklines=true,
        breakatwhitespace=true,
        columns=fullflexible,
        keepspaces=true,
        showstringspaces=false,
        escapeinside={(*@}{@*)}
    }
}
You are an expert mathematician specializing in graph drawing and computational geometry. 
Your task is to improve a constructor function that directly produces a drawing of a complete graph on (*@\textcolor{red}{[number\_of\_points]}@*) vertices in the unit square, minimizing the number of crossings. 
The best known bound is (*@\textcolor{red}{[best\_known\_lower\_bound]}@*) for n=(*@\textcolor{red}{[number\_of\_points]}@*). 

Key coding insights:
- must generate valid python code without syntax errors
- the main function calls run_packing, so dont change the function name
- make sure all comments are properly formatted

Key geometric insights:
- No three points should be collinear (use a robust construction strategy)
- The drawing can be scaled into [0,1]x[0,1]
- The drawing should have rotational symmetry by 120 degrees
- The crossing number can be counted as number of tuples of 4 points in convex position (Sylvester's 4-point problem viewpoint)

Focus on designing an explicit constructor that places each vertex in a specific position, rather than an iterative search algorithm.

Do NOT use Markdown.
Do NOT output code fences such as ``` or ```python.
Output only raw, executable Python code.

Do NOT include explanations, comments, or extra text.
Do NOT include debug prints, decorative strings, or error messages.
Only include the required program output.

Always produce a complete, correct, and self-contained Python program.
Double-check edge cases and ensure the code runs as-is.
\end{tcblisting}

As the initial candidate for the evolutionary search, we provided a simple program motivated by 3-fold symmetric configurations appearing in the literature~\cite{2010AbCeFeLeSa,2013AbFeSa,2024AvLeMe}. 
We begin with a three-ray configuration centered at the center of the unit square and perturb the points slightly to break the obvious collinearity of points. 
See \Cref{alg:initial_placement} for pseudocode of the complete initial program. 

\begin{algorithm}[htbp]
\caption{Constructing the Initial Point set $P_n$ of $n$ Points}
\label{alg:initial_placement}
\begin{algorithmic}[1]
\STATE $P_n \gets \emptyset$
\FOR{$i=0$ to $n-1$}
    \STATE $j \gets i\pmod 3$
    \STATE $\theta_i \gets \frac{2\pi}{3}j+\frac{i\pi}{10n}$ and $r_i \gets \frac{i}{2n}$
    \STATE $p_i \gets (0.5+r_i\cos\theta_i,\;0.5+r_i\sin\theta_i)$
    \STATE $P_n \gets P_n \cup \{p_i\}$
\ENDFOR
\RETURN Point set $P_n$
\end{algorithmic}
\end{algorithm}

\subsection{Evaluator}
\label{subsec:evaluator}

The evaluator assigns a score to the point set $P_n$ produced by each candidate program.
The score is a weighted sum of the number of convex 4-gons and the number of collinear triples in $P_n$. 
The number of convex 4-gons is  computed by enumerating all 4-subsets of $P_n$ and counting those  in convex position; 
this naive algorithm has runtime $\mcO(n^4)$.
If $P_n$ is not in general position, instead of declaring it infeasible, we penalize each  collinear triple in the score function.
In particular, each collinear triple is given weight $n-3$, the number of $4$-subsets containing that triple.
The resulting penalized score is computed in \Cref{alg:crossing_number}.

\begin{algorithm}[htpb]
\caption{Computing the Score $C(P_n)$ of an $n$-Point Set $P_n$}
\label{alg:crossing_number}
\begin{algorithmic}[1]
\STATE $C(P_n) \gets 0$
\FOR{each 4-subset $Q \subset P_n$}
    \STATE $C(P_n) \gets C(P_n)+1$ if $Q$ forms a convex 4-gon
\ENDFOR
\STATE $T \gets \textsc{CountCollinearTriples}(P_n)$
\STATE $C(P_n) \gets C(P_n) + (n-3) \times T$
\RETURN Score $C(P_n)$
\end{algorithmic}
\end{algorithm}

The evaluator also checks whether the output $P_n$ satisfies two basic validity conditions: all points must lie within the unit square, and no two points are identical.
If $P_n$ is valid, then it is assigned $V(P_n)=1$, otherwise it is assigned $V(P_n)=0$.
For a valid point set, we normalize the penalized score by $R(P_n)=\frac{C(P_n)}{C_n^{\mathrm{target}}}$, where $C_n^{\mathrm{target}}$ denotes the best known lower bound.
Since \texttt{OpenEvolve} only maximizes its score function whereas our objective is to minimize, we define the combined score $S(P_n)=\frac{100V(P_n)}{R(P_n)}$.
Thus, valid outputs with fewer convex $4$-gons receive higher combined scores, whereas invalid outputs receive a combined score of $0$.
See \Cref{alg:evaluation} for pseudocode of the complete evaluator.

\begin{algorithm}[htpb]
\caption{Evaluation of a Point Set $P_n$}
\label{alg:evaluation}
\begin{algorithmic}[1]
\STATE $C(P_n) \gets 
\textsc{ComputeScore}(P_n)$
\STATE $V \gets 1$ if $\forall p_i\in P_n, p_i\in[0,1]^2$ and $\forall i\neq j\Rightarrow p_i\neq p_j$; otherwise $V\gets0$
\STATE $R \gets C(P_n)/C_n^{\mathrm{target}}$
        \hfill{($C_n^{\mathrm{target}}$: the best known lower bound)}
\STATE $S(P_n) \gets 100V/R$
\RETURN Combined Score $S(P_n)$
\end{algorithmic}
\end{algorithm}

\subsection{Experimental Results}
\label{subsec:results_openevolve}

\begin{figure}[htpb]
    \centering
    \begin{subfigure}{0.45\textwidth}
        \centering
        \includegraphics[width=0.85\linewidth,angle=-90]{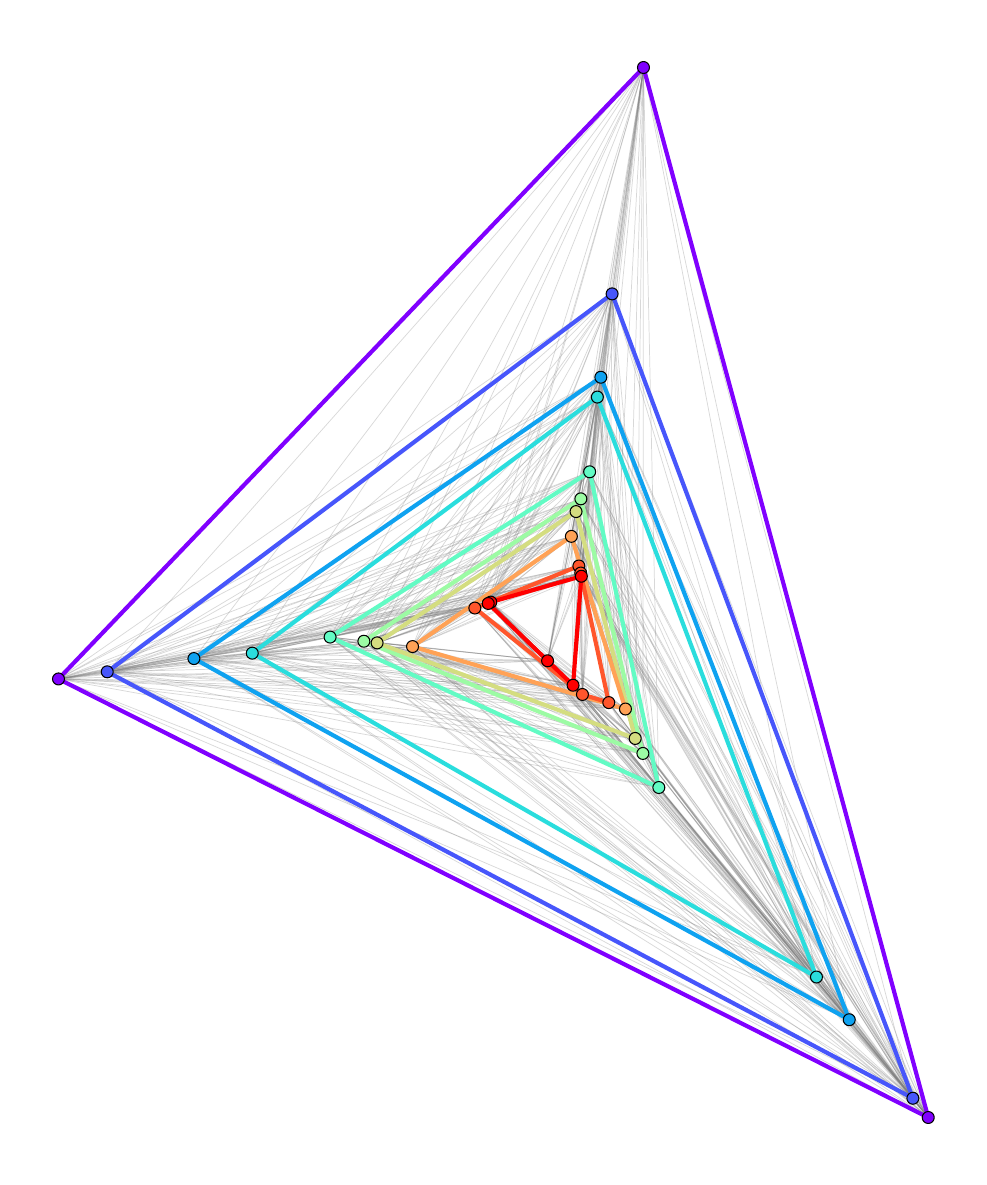} 
        \subcaption{34 points, 16619 crossings.}
    \end{subfigure}
    \begin{subfigure}{0.45\textwidth}
        \centering
        \includegraphics[width=\linewidth,angle=0]{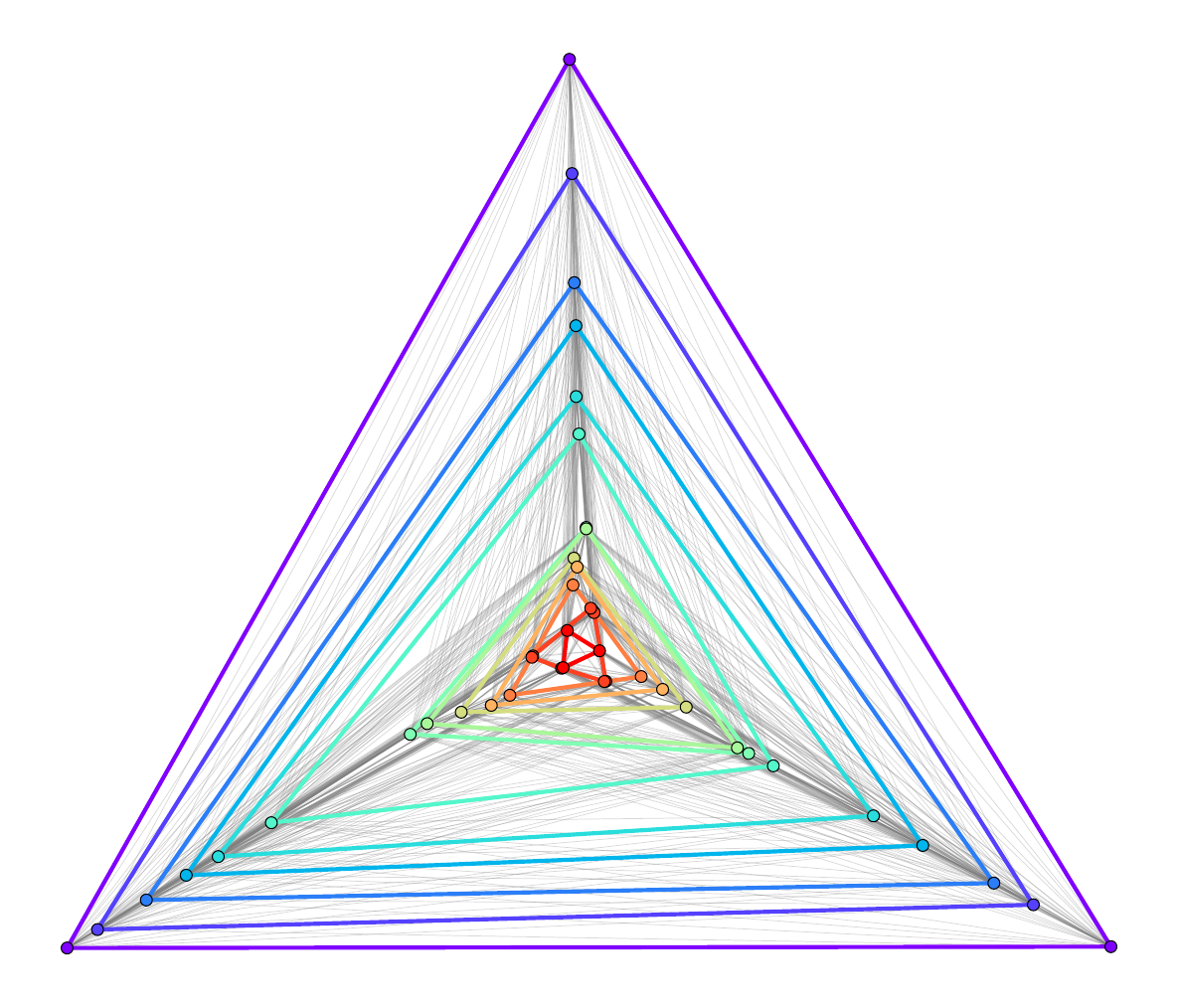}
        \subcaption{44 points, 49364 crossings.}
    \end{subfigure}
    \caption{The final point sets for $n\in\{34,44\}$ discovered by \texttt{OpenEvolve}, improving the best known upper bounds from 16620 to 16619 and from 49370 to 49364, respectively. 
    }
    \label{fig:placements_34_44}
\end{figure}

\begin{figure}[htpb]
    \centering
    \begin{subfigure}{0.3\textwidth}
        \centering
        \includegraphics[width=0.9\linewidth,angle=90]{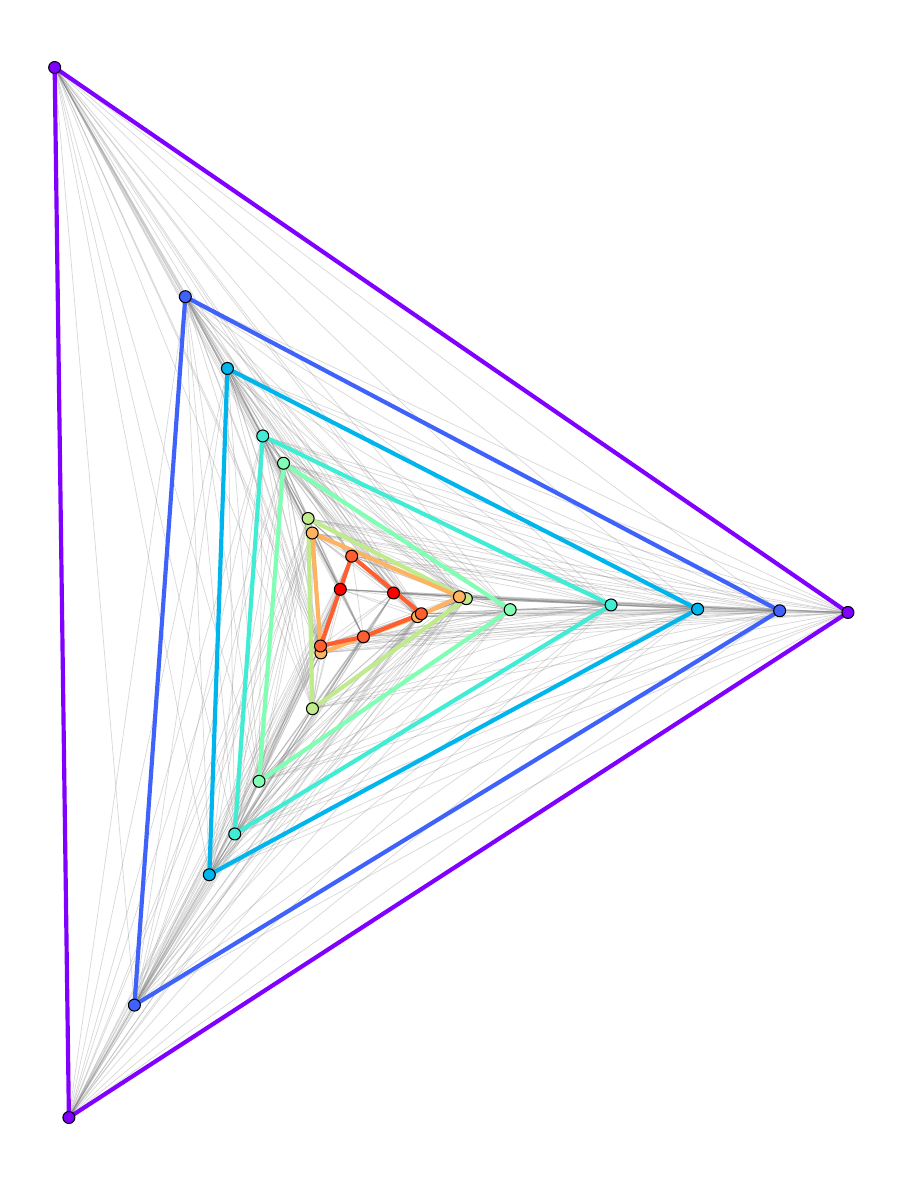}
        \subcaption{28 points, 7234 crossings.}
    \end{subfigure}
    \hspace{1.em}
    \begin{subfigure}{0.3\textwidth}
        \centering
        \includegraphics[width=\linewidth,angle=90]{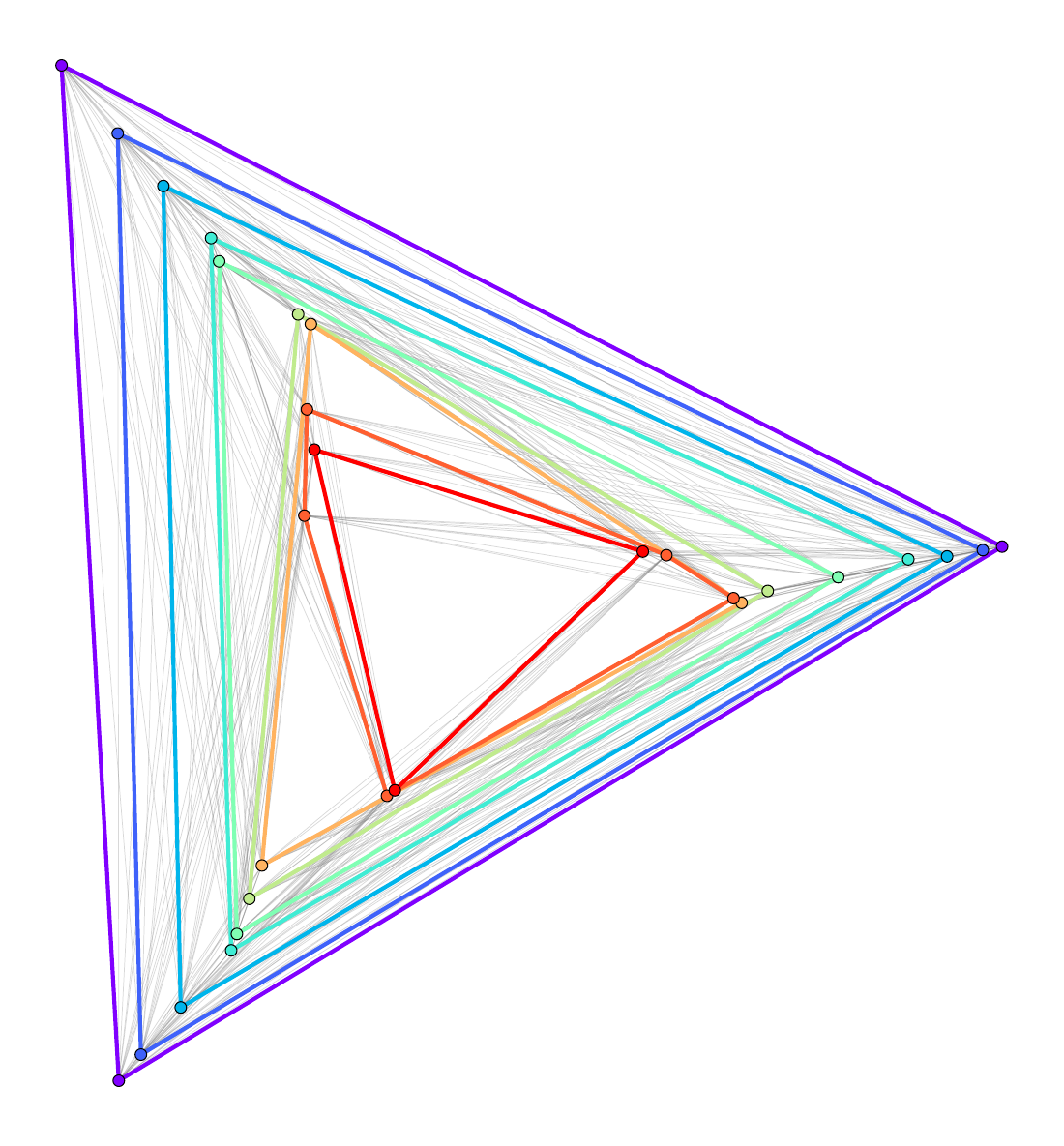}
        \subcaption{29 points, 8423 crossings.}
    \end{subfigure}
    \hspace{1.em}
    \begin{subfigure}{0.3\textwidth}
        \centering
        \includegraphics[width=\linewidth,angle=90]{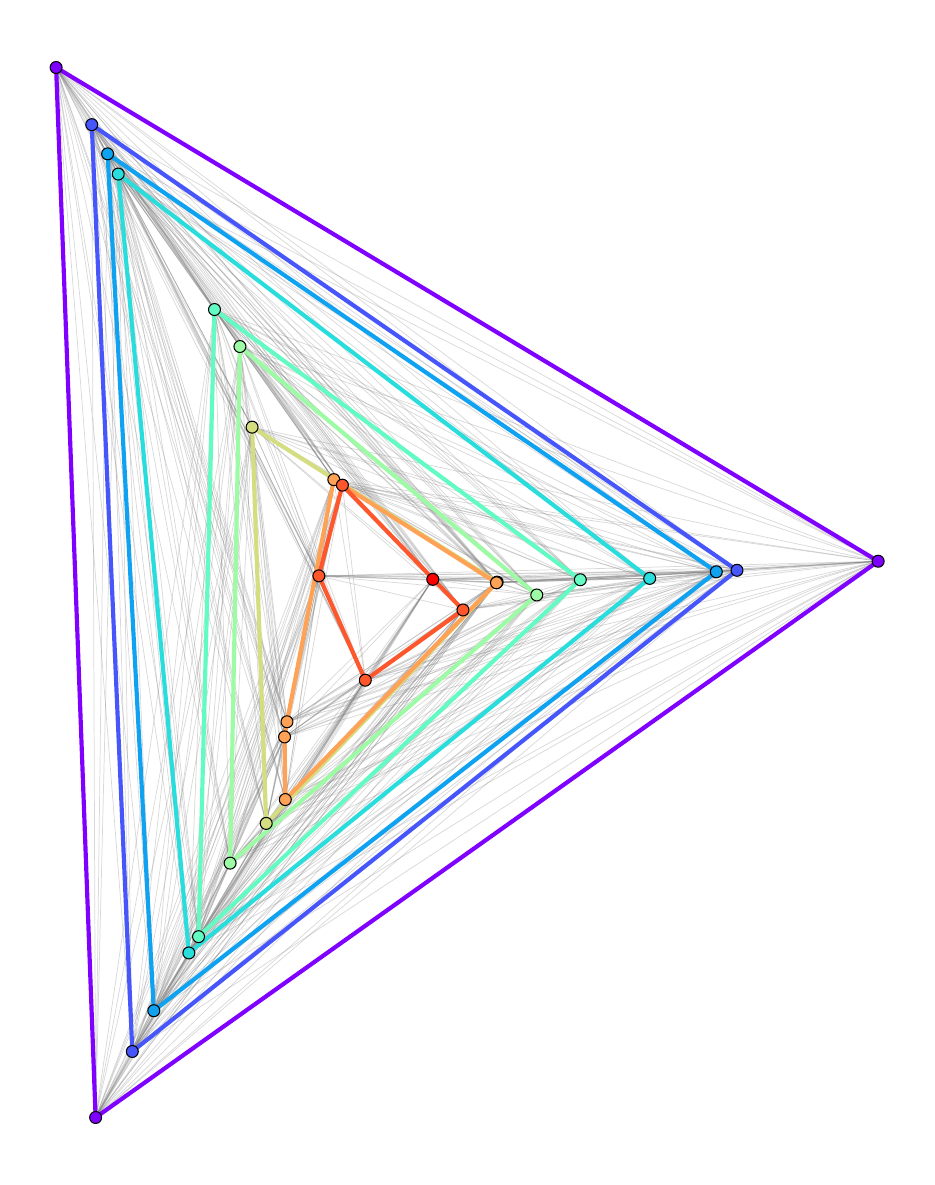}
        \subcaption{31 points, 11213 crossings.}
    \end{subfigure}
    \begin{subfigure}{0.3\textwidth}
        \centering
        \includegraphics[width=0.99\linewidth,angle=90]{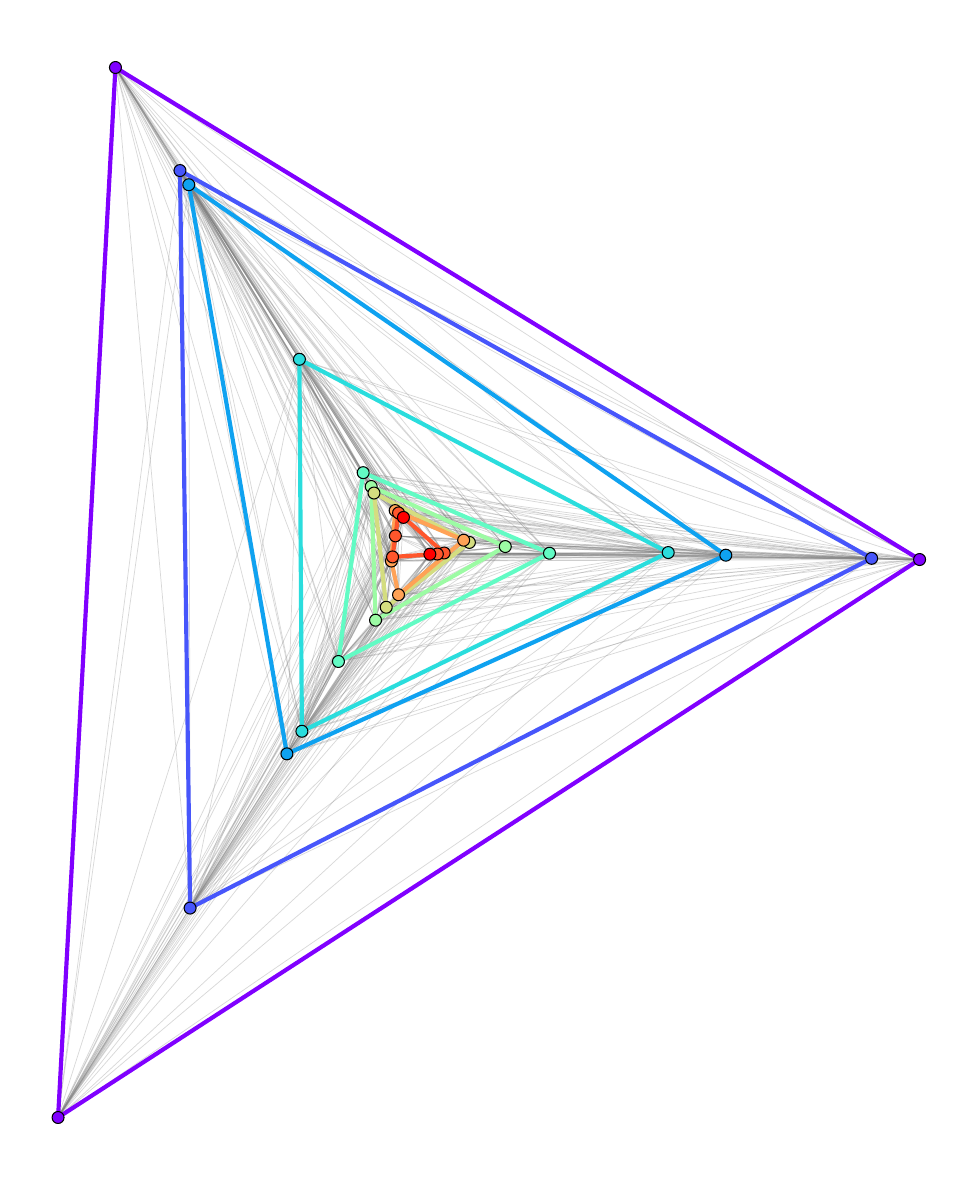}
        \subcaption{32 points, 12836 crossings.}
    \end{subfigure}
    \hspace{1.em}
    \begin{subfigure}{0.3\textwidth}
        \centering
        \includegraphics[width=\linewidth,angle=90]{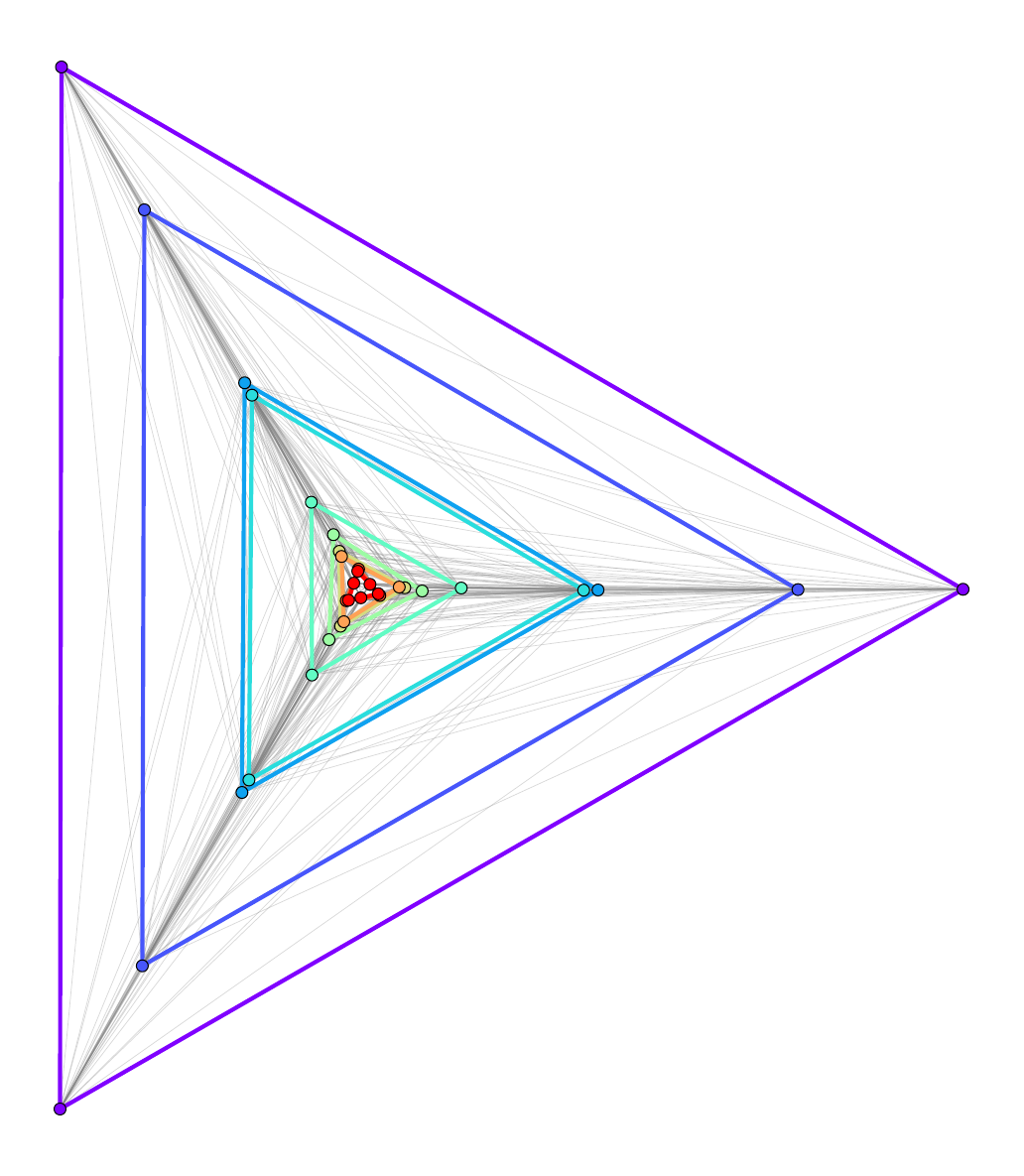}
        \subcaption{33 points, 14634 crossings.}
    \end{subfigure}
    \hspace{1.em}
    \begin{subfigure}{0.3\textwidth}
        \centering
        \includegraphics[width=\linewidth,angle=90]{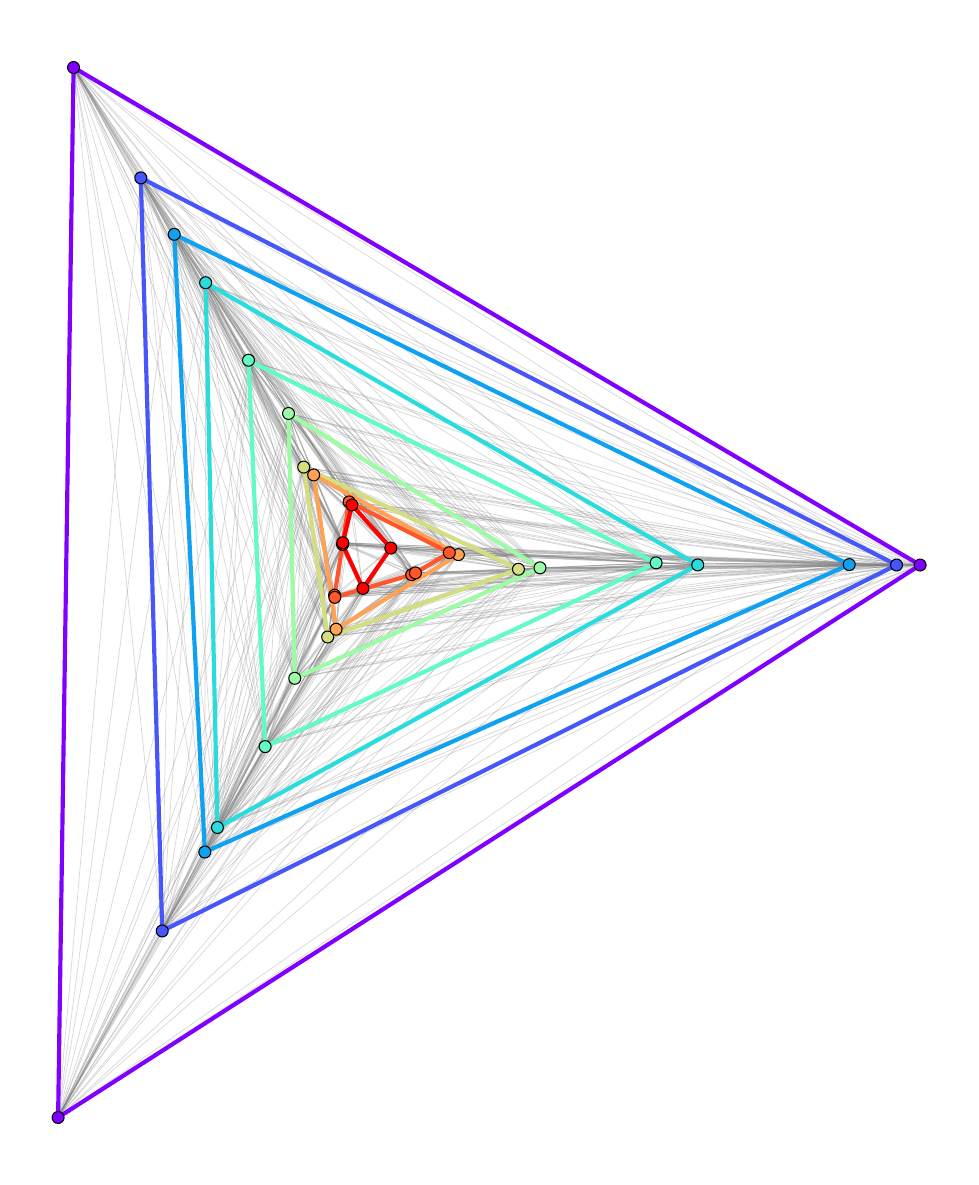}
        \subcaption{35 points, 18808 crossings.}
    \end{subfigure}
    \begin{subfigure}{0.3\textwidth}
        \centering
        \includegraphics[width=\linewidth,angle=90]{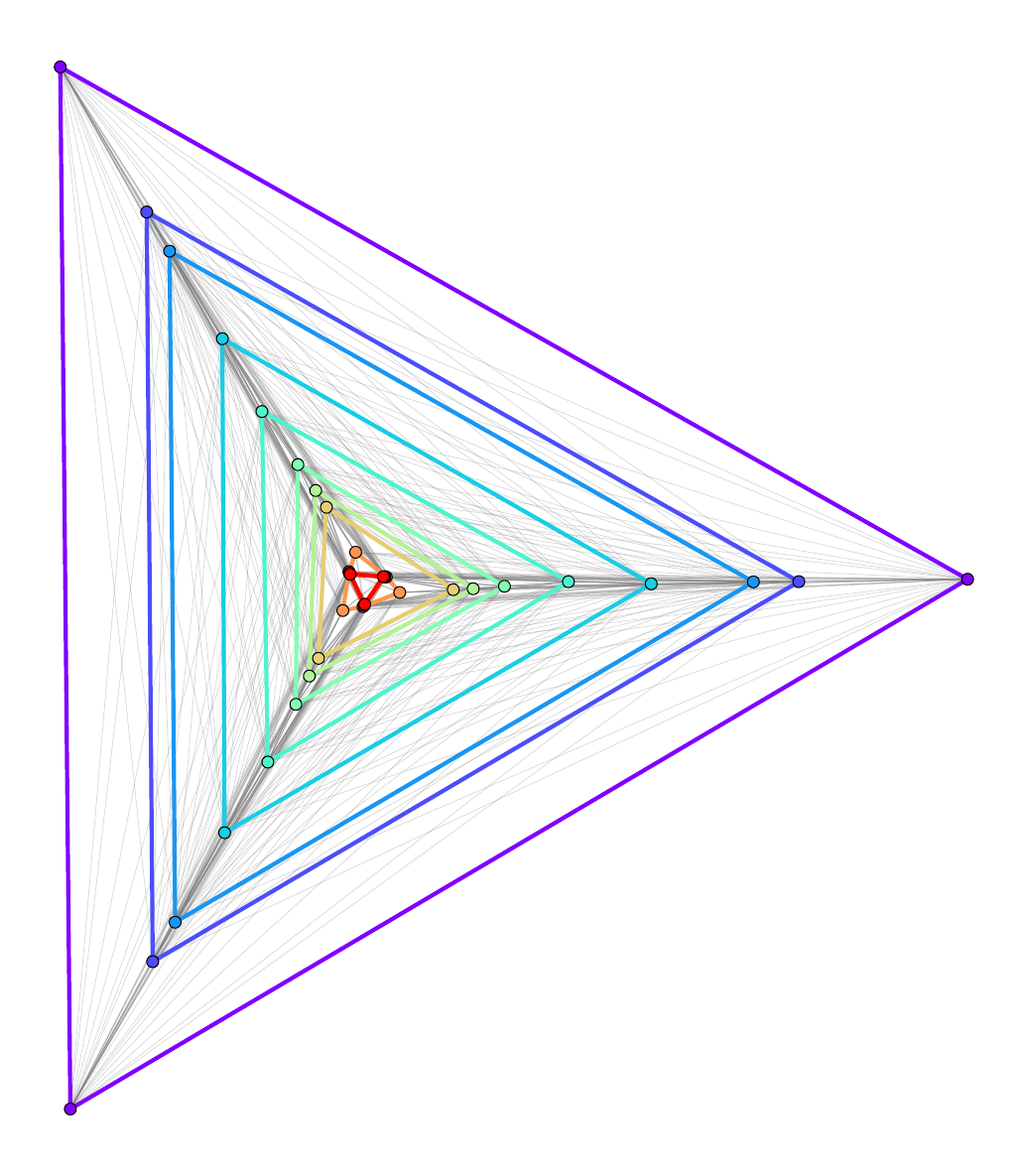}
        \subcaption{36 points, 21174 crossings.}
    \end{subfigure}
    \hspace{1.em}
    \begin{subfigure}{0.3\textwidth}
        \centering
        \includegraphics[width=\linewidth,angle=-90]{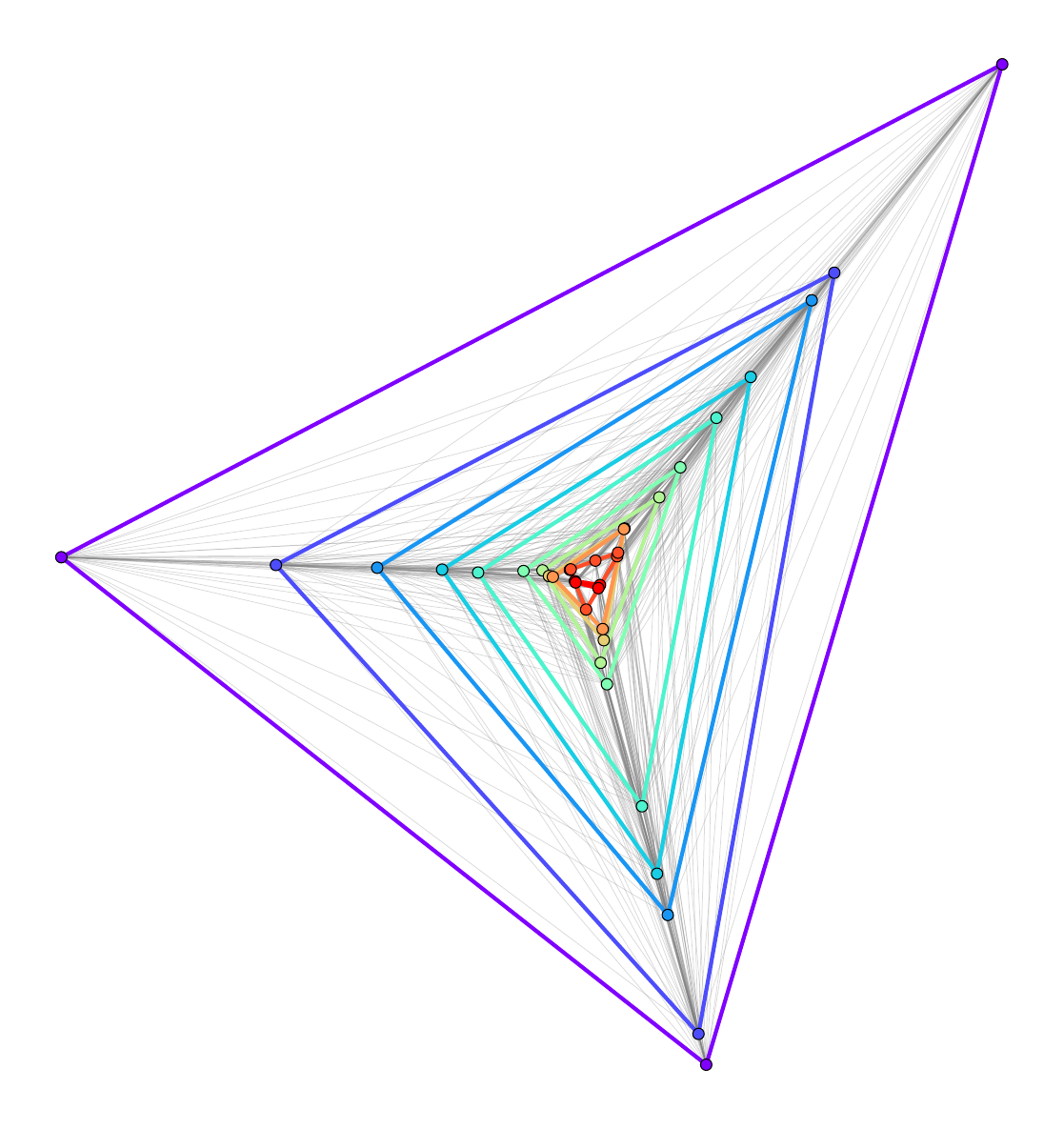}
        \subcaption{37 points, 23801 crossings.}
    \end{subfigure}
    \hspace{1.em}
    \begin{subfigure}{0.3\textwidth}
        \centering
        \includegraphics[width=\linewidth,angle=-90]{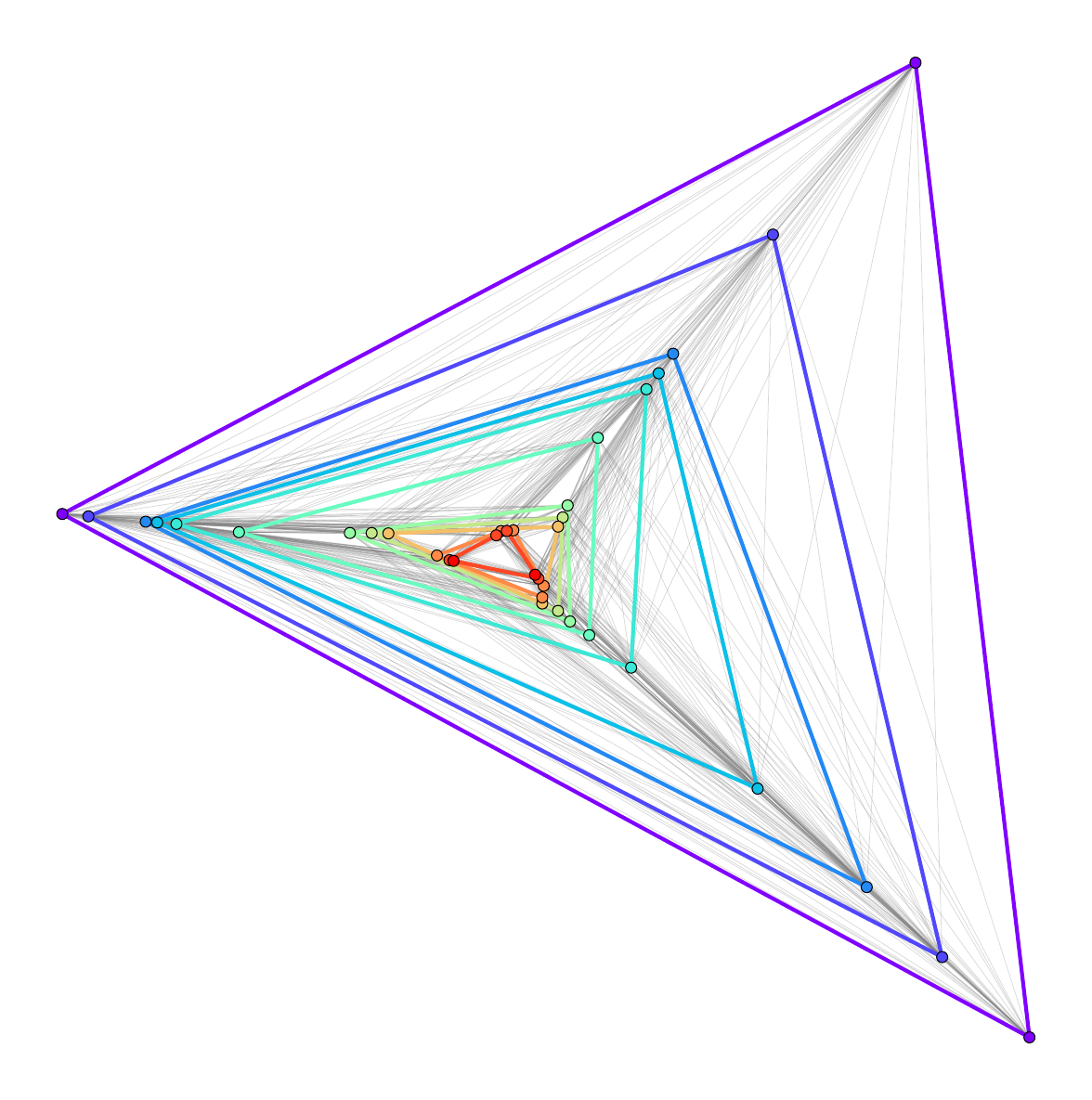}
        \subcaption{38 points, 26635 crossings.}
    \end{subfigure}
    \caption{The final point sets by \texttt{OpenEvolve} and their rectilinear crossing numbers for $n\in\{28,29\} \cup \{31,32,33\}\cup\{35,\ldots,38\}$.}
    \label{fig:placements}
\end{figure}

We applied the above approach to  $n\in\{28,29\}\cup\{31,\ldots,38\}\cup\{44, 46, 49, 50\}$. 
For $n=34$ and $n=44$, \texttt{OpenEvolve} found programs generating constructions improving  upon the best known upper bounds.
For $n=34$, the upper bound was reduced from $16620$ to $16619$, first found at iteration $20725$.
For $n=44$, the upper bound was reduced from $49370$ to $49364$, first found at iteration $20386$.
The final point sets for $n=34$ and $n=44$ are shown in \Cref{fig:placements_34_44}. 
For $n\in\{28,29\}\cup\{31,32,33\}\cup\{35,\ldots,38\}$, \texttt{OpenEvolve} rediscovered constructions attaining the best known upper bounds, see \Cref{fig:placements}.
For the remaining cases $n\in\{46, 49, 50\}$, however, \texttt{OpenEvolve} failed to recover the best known upper bounds within the 100000 iterations. 
Thus, among the 14 values of $n$, \texttt{OpenEvolve} improved the best known upper bound in two cases, matched it in nine cases, and failed to recover it in three cases. 
All point sets are visualized by convex layers using the peeling process of \cite{choi2020layer}.
Points in the same layer are assigned the same color. 

\section{Convex 4-gons \& Rectilinear Crossing Numbers with AlphaEvolve}
\label{sec:results_alphaevolve}

Motivated by the promising results obtained with \texttt{OpenEvolve} as discussed in \Cref{sec:results_openevolve}, we next applied \texttt{AlphaEvolve} to the rectilinear crossing number problem. 
Like \texttt{OpenEvolve}, \texttt{AlphaEvolve} operates with a problem specific prompt, an initial program, and an evaluator. 
A key difference is that these components need not be handcrafted: \texttt{AlphaEvolve} can generate them using its built-in LLM,  Gemini.
In addition, our \texttt{AlphaEvolve} experiments used the hardware and software infrastructure provided by Google DeepMind. 

In what follows, we briefly describe the main differences between the components generated by \texttt{AlphaEvolve} and their handcrafted counterparts used in the \texttt{OpenEvolve} experiments described in \Cref{sec:results_openevolve}. 
In particular, the prompts are similar, whereas the initial programs and evaluators differ more substantially.
Each experiment consists of 10000 iterations, with each candidate program allowed to evolve for at most 500 seconds.
The prompt, and the pseudocode for the initial program and evaluator used in our final setting are in Appendix~\ref{appx:alphaevolve} and the Supplementary Material. 
These settings are shared across all values of $n$.

\subsection{Initial Program}\label{subsec:alpha_initial_program}

In contrast to the handcrafted initial program used in the \texttt{OpenEvolve} experiments, \texttt{AlphaEvolve} generated a more elaborate initial program, which we subsequently verified. 
The initial program first places the $n$ points equally spaced on a circle of radius $0.4$ centered at $(0.5, 0.5)$, and then applies a greedy randomized local search. 
During the search, a point is selected uniformly at random and is perturbed by a randomly sampled displacement. 
The magnitude of the perturbation decreases over time but remains strictly positive, allowing larger moves early in the search and gradually smaller moves later. 
If a perturbed point lies outside the unit square, it is projected onto the boundary. 
The perturbation is accepted if and only if it strictly reduces the number of crossings; otherwise, the point is restored to its previous position.
The search continues until the prescribed time limit is reached.

\subsection{Evaluator}\label{subsec:alpha_evaluator}

\texttt{AlphaEvolve} also generated a more computationally efficient evaluator for counting convex $4$-gons.
Compared with the naive $\mcO(n^4)$ algorithm in \Cref{alg:crossing_number}, the generated evaluator uses a practical $\mcO(n^3)$ algorithm~\cite{2001Welzl,2004LoVeWaWe} for computing the number of convex $4$-gons determined by $n$ points. 
Although algorithms with $\mcO(n^2)$ and $\mcO(n^2\log n)$ running times are also known~\cite{1991RoWoZhWa,2014FaLo}, 
since we consider $n\leq 100$, we use the $\mcO(n^3)$ algorithm, whose implementation is short, transparent, and easy to verify. 
Moreover, our algorithm for checking general position examines all $\binom{n}{3}$ triples of points, and thus takes $\mcO(n^3)$ time. 
Consequently, the $\mcO(n^3)$ counting algorithm does not increase the asymptotic runtime of our overall evaluator.

To independently verify the constructions obtained by \texttt{AlphaEvolve}, we also implemented a separate naive $\mcO(n^4)$ algorithm that counts the number of convex 4-gons from the order types of the points. 
We emphasize that  correctness is more important than computational efficiency for this independent verification.
We also used this independent implementation to further analyze the point sets produced by \texttt{AlphaEvolve}.
In particular, we examined subsets of the final point sets produced by \texttt{AlphaEvolve},
and obtained an improved construction for a smaller value of $n$ that was not found when \texttt{AlphaEvolve} was run directly on that value. 
Namely, an improved point set of 90 points was contained in the final point set of 96 points. 
We discuss this example in more detail in \Cref{subsec:results_alphaevolve}.

\subsection{Experimental Results}\label{subsec:results_alphaevolve}

Using \texttt{AlphaEvolve}, we conducted experiments for all 72 open cases with $n \leq 100$.
In the first run on these 72 cases, \texttt{AlphaEvolve} found constructions improving the best known upper bounds for 50 cases and  constructions matching the best known upper bounds for 9 cases.
For the remaining 13 cases, namely $n \in \{33, 40, 49, 57, 68, 75, 77, 79, 82, 83, 88, 89, 90 \}$, the first run either did not recover the best known upper bound or encountered an execution error.
We thus executed an additional run on these 13 cases. 
In the second run, \texttt{AlphaEvolve} improved the best known upper bounds for 4 cases and matched the best known upper bounds for 2 cases, while the remaining 7 cases did not recover the best known upper bounds.  
\Cref{table:second_run} summarizes the first-run results for the 13 cases for which a second-run was performed.

\begin{table}[htpb]
\centering
\footnotesize
\setlength{\tabcolsep}{3pt}
\begin{tabular}{rrrrr|rrrrr|rrrrr}
\toprule
$n$ & Lower & Upper & $1^{\textrm{st}}$ run & $\Delta$~ &
$n$ & Lower & Upper &  $1^{\textrm{st}}$ run & $\Delta$~ &
$n$ & Lower & Upper &  $1^{\textrm{st}}$ run & $\Delta$~ \\
\midrule

33 & 14626 & 14634 & -~~~ & -~ &
\negblock{75}{450078}{450492}{450498}{6} &
\negblock{83}{682308}{682976}{682978}{2} \\

\negblock{40}{33048}{33070}{33072}{2} &
\negblock{77}{501531}{502011}{502021}{10} &
\negblock{88}{866947}{867887}{867992}{105} \\

\negblock{49}{77362}{77420}{77426}{6} &
\negblock{79}{557191}{557741}{557775}{34} &
\negblock{89}{907990}{908940}{908944}{4} \\

57 & 145030 & 145164 & -~~~ & -~ &
\negblock{82}{649190}{649859}{649862}{3} &
\negblock{90}{950372}{951379}{951381}{2} \\

\negblock{68}{300767}{301057}{301108}{51} &
& & & &
& & & & \\

\bottomrule
\end{tabular}

\caption{First-run results for cases selected for another run. \setlength{\fboxsep}{1pt}{\colorbox{red!12}{Red rows}} are runs that did not recover the best known upper bounds. \fcolorbox{black}{white}{White rows} are runs that encountered execution errors.}

\label{table:second_run}
\end{table}

\begin{figure}[htpb]
    \centering
    \begin{subfigure}{0.75\textwidth}
        \centering
        \includegraphics[width=\linewidth]{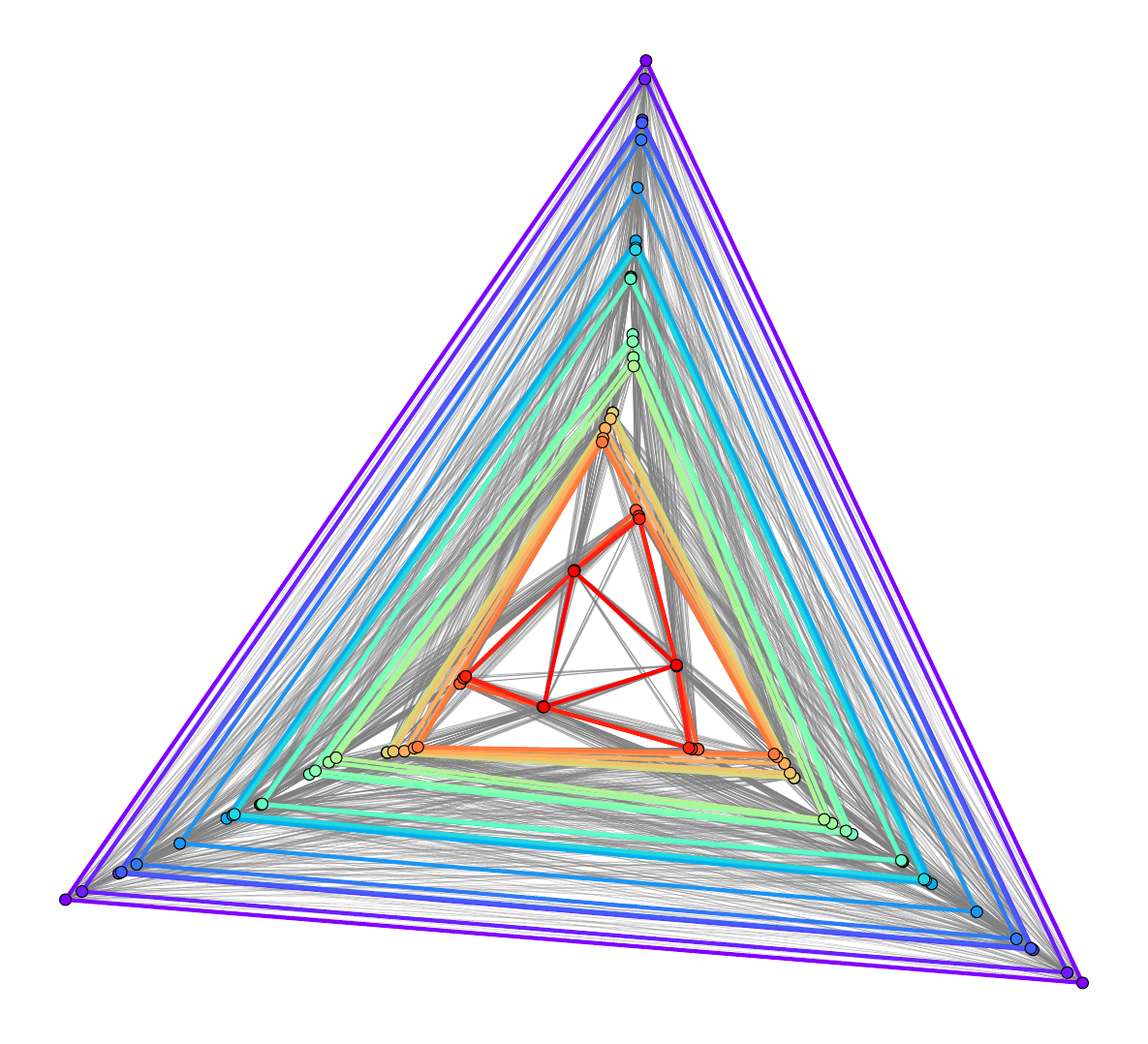}
        \subcaption{90 points,  951357 crossings.}
    \end{subfigure}

    \begin{subfigure}{0.75\textwidth}
        \centering
        \includegraphics[width=\linewidth]{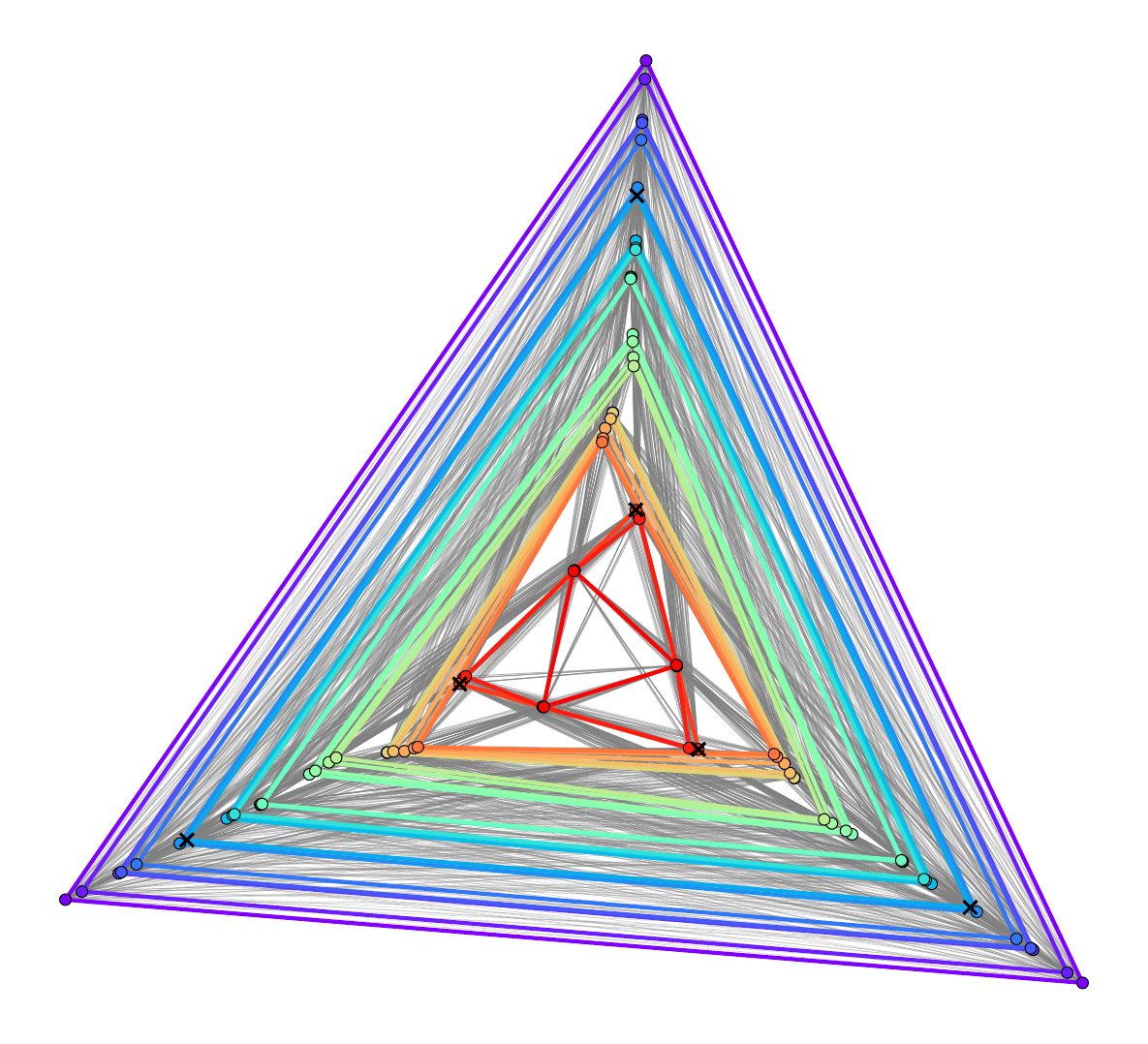}
        \subcaption{96 points,  1238526 crossings.}
    \end{subfigure}
    
    \caption{The final point sets and their rectilinear crossing numbers for $n\in\{90, 96\}$.
    The point set for $n=96$ was discovered by \texttt{AlphaEvolve}, and the point set for $n=90$ was obtained by removing the points marked by $\times$.
    The three outer-most $\times$'s form exactly the $7^{\mathrm{th}}$ layer, while the three inner $\times$'s are contained in the $24^{\mathrm{th}}$ layer (together with three other points) in the peeling process \cite{choi2020layer}.}
    \label{fig:90+96placements}
\end{figure}

Notably, the improvement for $n=90$ did not come from either of the two runs of \texttt{AlphaEvolve} for $n=90$.
Rather, during the analysis of the final point sets for all values of $n$, we discovered that the point set obtained for $n=96$ contained a point set on $90$ points with 951357 convex 4-gons, improving the previous upper bound of 951379. 
Interestingly, the six points removed from the point set for $n=96$ have a notable relationship with its convex layers under the peeling process~\cite{choi2020layer}.
The three outer-most removed points form the entire $7^{\mathrm{th}}$ layer, while the three inner removed points belong to the $24^{\mathrm{th}}$ layer along  with three other points. 
The point sets for $n\in\{90, 96\}$ are shown in \Cref{fig:90+96placements}.

\begin{figure}[htpb]
    \centering
    \begin{subfigure}{0.45\textwidth}
        \centering
        \includegraphics[width=\linewidth,angle=-90]{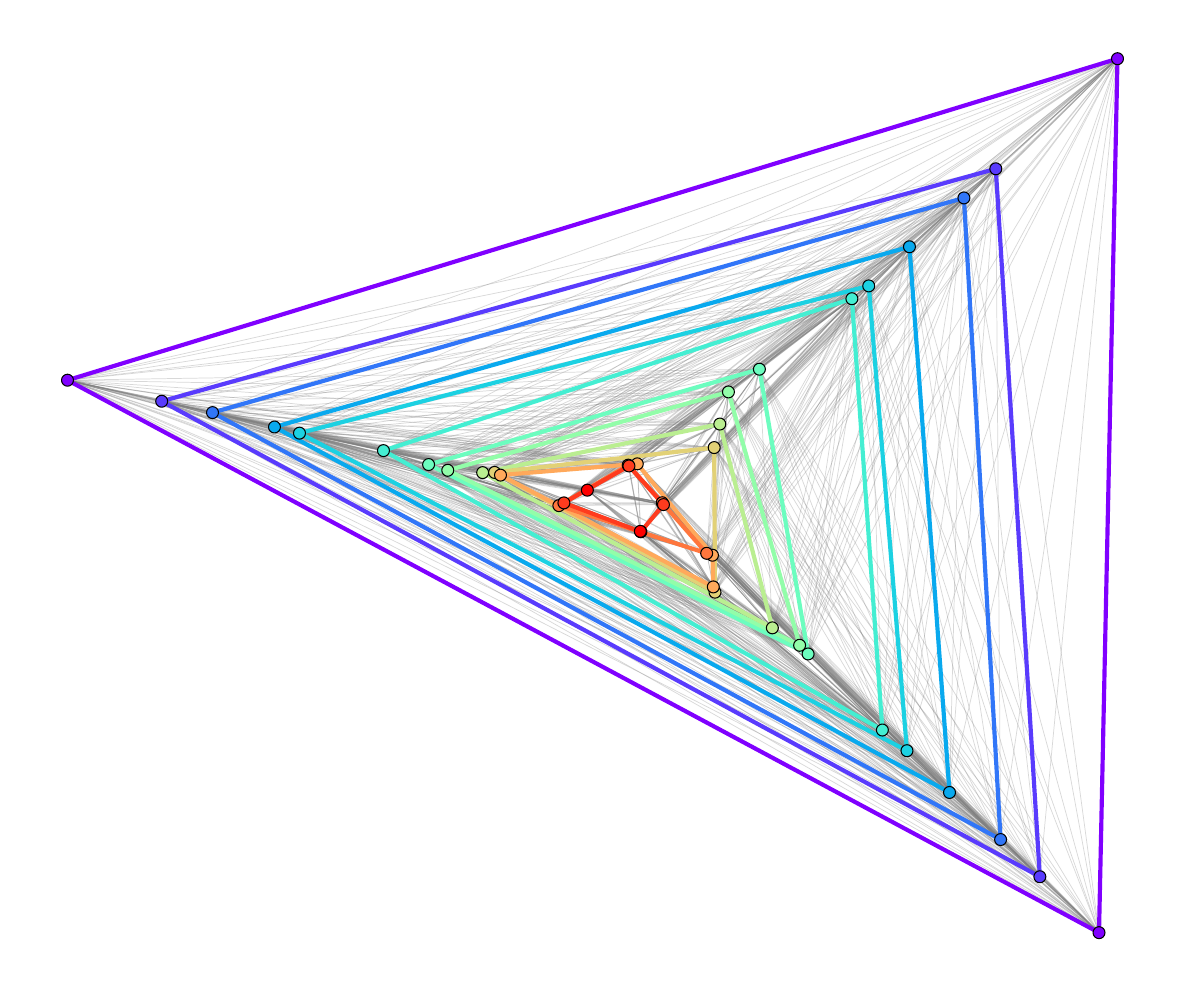}
        \subcaption{44 points, 49361 crossings.}
    \end{subfigure}
    \hspace{1.em}
    \begin{subfigure}{0.45\textwidth}
        \centering
        \includegraphics[width=\linewidth,angle=-90]{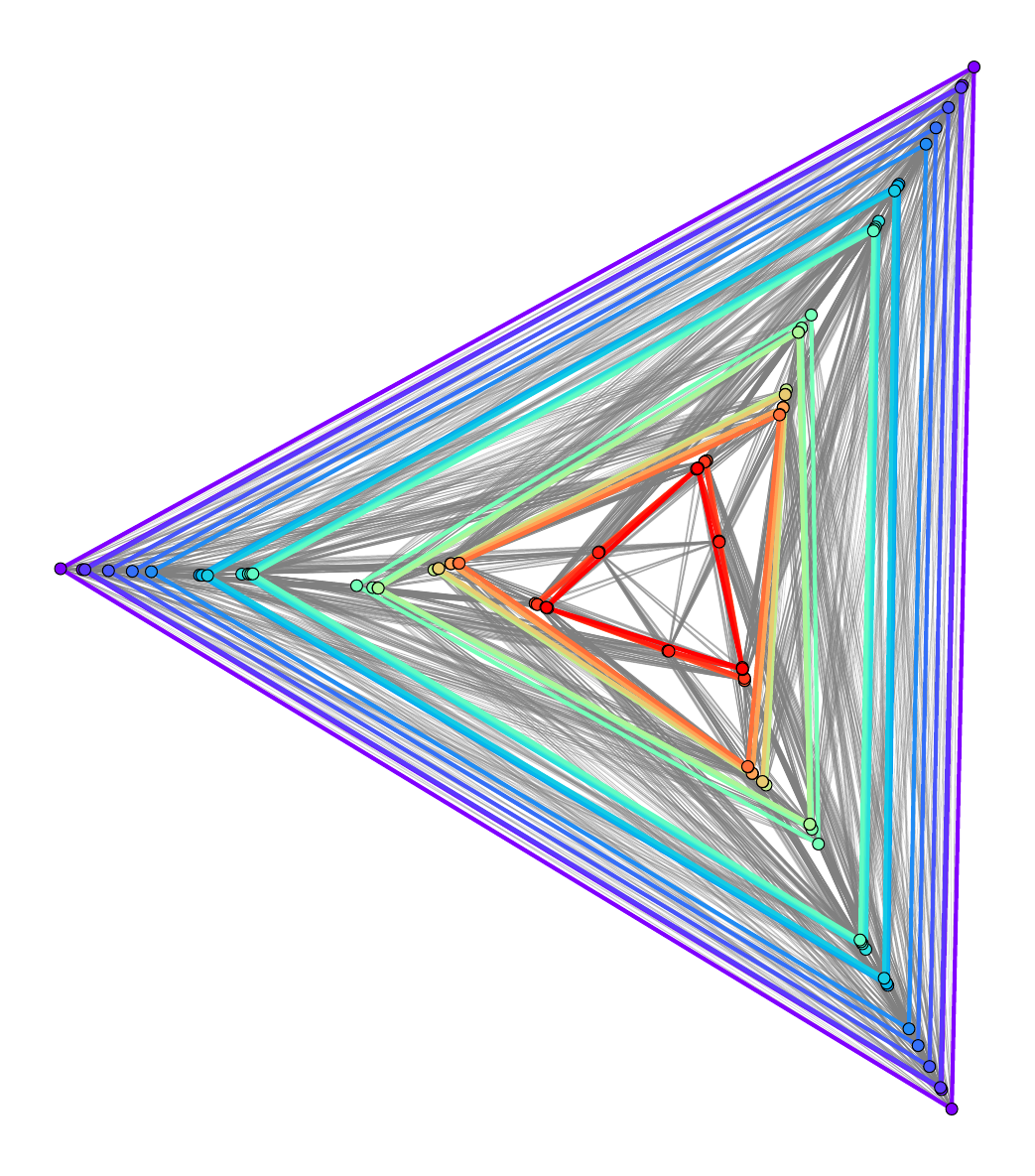}
        \subcaption{99 points, 1404426 crossings.}
    \end{subfigure}
    \caption{The final point sets by \texttt{AlphaEvolve} and their rectilinear crossing numbers for $n\in\{44,99\}$. These are the largest relative and absolute improvements. }
    \label{fig:44+99placements}
\end{figure}

Among the improved upper bounds, the largest absolute improvement is from 1404592 to 1404426 for $n=99$, an improvement of 166.
The largest relative improvement is from $49370$ to $49361$ for $n=44$, an improvement of $\frac{49370-49361}{49370}\cdot 100>0.01822\%$.
Note that \texttt{AlphaEvolve}  further improved the bound of 49364 for $n=44$ obtained by \texttt{OpenEvolve} in \Cref{sec:results_openevolve}.
For visualization of the final point sets, see \Cref{fig:44+99placements}.

Overall, among the 72 open cases, \texttt{AlphaEvolve} improved the best known upper bounds for 55 cases, matched the best known upper bounds for 11 cases, and did not recover the best known upper bounds for the remaining 6 cases.
Of the 55 improved cases, 50 were obtained in the first run, 4 in the second run, and the last case was obtained indirectly from the final point set on a different number of points. 
Of the 11 matched cases, 9 were obtained in the first run and 2 in the second run. 
For the remaining 6 cases, \texttt{AlphaEvolve} did not recover the best known upper bounds after two runs.
\Cref{tab:alphaevolve-results} summarizes these outcomes. 

\begin{table}[htpb]
\centering
\footnotesize
\begin{tabular}{lrrrr}
\hline
Outcome &  $1^{\textrm{st}}$ run &  $2^{\textrm{nd}}$ run & Other & Final \\
\hline
Improved best known bound& 50~~~~ & 4 & 1\textsuperscript{*} & 55 \\
Matched best known bound & 9~~~~ & 2 & 0~ & 11 \\
Did not rediscover best known bound & $13^{\times\times}$ & 7 & $-1^*$ & 6 \\
\hline
Total & 72~~~~ & 13 & 0~ & 72 \\
\hline
\end{tabular}
\caption{Performance of \texttt{AlphaEvolve} on the 72 open cases. *One of the 55 improved values was a subset of another improved case. $^{\times\times}$ indicates two errored cases were counted.}
\label{tab:alphaevolve-results}
\end{table}

Finally, \Cref{table:newRCN} has the best upper bounds for all values of $n$ implied by our constructions.

\begin{table}[htpb]
\centering
\footnotesize
\setlength{\tabcolsep}{2.75pt}

\begin{tabular}{rrrrr|rrrrr|rrrrr}
\toprule
\multicolumn{1}{c}{$n$} &
\multicolumn{1}{c}{Lower} &
\multicolumn{1}{c}{Upper} &
\multicolumn{1}{c}{NEW} &
\multicolumn{1}{c|}{$\Delta$} &
\multicolumn{1}{c}{$n$} &
\multicolumn{1}{c}{Lower} &
\multicolumn{1}{c}{Upper} &
\multicolumn{1}{c}{NEW} &
\multicolumn{1}{c|}{$\Delta$} &
\multicolumn{1}{c}{$n$} &
\multicolumn{1}{c}{Lower} &
\multicolumn{1}{c}{Upper} &
\multicolumn{1}{c}{NEW} &
\multicolumn{1}{c}{$\Delta$}
\\
\midrule

\grayblock{26}{}{}{}{} &
\posblock{51}{91374}{91446}{91440}{-6} &
\posblock{76}{475305}{475773}{475753}{-20} \\

\grayblock{27}{}{}{}{} &
\posblock{52}{99073}{99161}{99148}{-13} &
\negblock{77}{501531}{502011}{502021}{10} \\

\growblock{28}{7233}{7234}{7234}{0} &
\posblock{53}{107251}{107347}{107339}{-8} &
\posblock{78}{528738}{529278}{529252}{-26} \\

\growblock{29}{8421}{8423}{8423}{0} &
\posblock{54}{115878}{115975}{115965}{-10} &
\negblock{79}{557191}{557741}{557759}{18} \\

\grayblock{30}{}{}{}{} &
\posblock{55}{125087}{125207}{125189}{-18} &
\posblock{80}{586684}{587280}{587276}{-4} \\

\growblock{31}{11207}{11213}{11213}{0} &
\posblock{56}{134798}{134917}{134907}{-10} &
\posblock{81}{617310}{617930}{617904}{-26} \\

\growblock{32}{12830}{12836}{12836}{0} &
\posblock{57}{145030}{145164}{145152}{-12} &
\posblock{82}{649190}{649859}{649850}{-9} \\

\growblock{33}{14626}{14634}{14634}{0} &
\posblock{58}{155900}{156042}{156030}{-12} &
\negblock{83}{682308}{682976}{682980}{4} \\

\posblock{34}{16613}{16620}{16619}{-1} &
\posblock{59}{167344}{167506}{167484}{-22} &
\posblock{84}{716507}{717276}{717252}{-24} \\

\growblock{35}{18796}{18808}{18808}{0} &
\posblock{60}{179354}{179523}{179508}{-15} &
\posblock{85}{752217}{752971}{752953}{-18} \\

\growblock{36}{21164}{21174}{21174}{0} &
\posblock{61}{192095}{192265}{192257}{-8} &
\posblock{86}{789077}{789911}{789899}{-12} \\

\growblock{37}{23785}{23801}{23801}{0} &
\posblock{62}{205437}{205634}{205624}{-10} &
\posblock{87}{827289}{828125}{828105}{-20} \\

\posblock{38}{26621}{26635}{26634}{-1} &
\posblock{63}{219457}{219659}{219639}{-20} &
\posblock{88}{866947}{867887}{867842}{-45} \\

\growblock{39}{29691}{29715}{29715}{0} &
\posblock{64}{234223}{234447}{234431}{-16} &
\growblock{89}{907990}{908940}{908940}{0} \\

\posblock{40}{33048}{33070}{33068}{-2} &
\posblock{65}{249732}{249962}{249952}{-10} &
\posblock{90}{950372}{951379}{951357}{-22} \\

\posblock{41}{36674}{36700}{36698}{-2} &
\posblock{66}{265888}{266151}{266130}{-21} &
\posblock{91}{994394}{995478}{995424}{-54} \\

\posblock{42}{40561}{40590}{40587}{-3} &
\posblock{67}{282974}{283238}{283234}{-4} &
\posblock{92}{1039840}{1040946}{1040900}{-46} \\

\posblock{43}{44796}{44826}{44824}{-2} &
\negblock{68}{300767}{301057}{301103}{46} &
\posblock{93}{1086725}{1087899}{1087841}{-58} \\

\posblock{44}{49324}{49370}{49361}{-9} &
\posblock{69}{319389}{319691}{319671}{-20} &
\posblock{94}{1135377}{1136586}{1136565}{-21} \\

\growblock{45}{54181}{54213}{54213}{0} &
\posblock{70}{338913}{339252}{339243}{-9} &
\posblock{95}{1185551}{1186887}{1186821}{-66} \\

\posblock{46}{59410}{59463}{59457}{-6} &
\posblock{71}{359311}{359645}{359641}{-4} &
\posblock{96}{1237263}{1238662}{1238526}{-136} \\

\posblock{47}{65015}{65059}{65055}{-4} &
\posblock{72}{380531}{380925}{380898}{-27} &
\posblock{97}{1290844}{1292312}{1292242}{-70} \\

\posblock{48}{70948}{71010}{71007}{-3} &
\posblock{73}{402798}{403180}{403174}{-6} &
\posblock{98}{1346029}{1347559}{1347483}{-76} \\

\negblock{49}{77362}{77420}{77422}{2} &
\posblock{74}{425980}{426398}{426382}{-16} &
\posblock{99}{1402932}{1404592}{1404426}{-166} \\

\posblock{50}{84146}{84223}{84215}{-8} &
\negblock{75}{450078}{450492}{450498}{6} &
\posblock{100}{1459912}{1463457}{1463320}{-137} \\

\bottomrule
\end{tabular}

\caption{Final results by \texttt{AlphaEvolve} on the rectilinear crossing number of the complete graph $K_n$. \setlength{\fboxsep}{1pt}{\colorbox{blue!12}{Blue rows}} improved the best known bounds, \setlength{\fboxsep}{1pt}{\colorbox{green!12}{green rows}} rediscovered the best known bounds, and \setlength{\fboxsep}{1pt}{\colorbox{red!12}{red rows}} did worse than the existing bounds. \setlength{\fboxsep}{1pt}{\colorbox{gray!40}{Gray rows}} are already tight bounds.}

\label{table:newRCN}
\end{table}

\section{Convex 5-gons \& Convex 6-gons with Flag Algebras}
\label{sec:flags}

For the convex $k$-gon problem, we apply flag algebras to \emph{order types}.
The order type of a point configuration in general position records the orientation of every ordered triple of points, and therefore determines 
which subsets are in convex position. 
Goaoc, Hubard, de Joannis de Verclos, Sereni, and Volec~\cite{goaoc2018} were first to use flag algebras for order types and obtained \Cref{thm:old_flags}, the previous best lower bounds for $c_5$ and $c_6$. 
We build upon their approach and extend the underlying computation to larger order types resulting in  \Cref{thm:flags}.

As a first step, we developed an independent implementation and verified that it reproduces the bounds in \cite{goaoc2018}. 
A key ingredient is the enumeration of order types of small point sets, which was done by Aichholzer~\cite{OswinAichholzeraposs}.
There are 3315, 158817, 14309547 order types for $t=8, 9, 10$ points, respectively. 
Computations in~\cite{goaoc2018} used all 3315 order types on 8 points. 
Our implementation handles all  158817 order types on 9 points, leading to the improved lower bounds in \Cref{thm:flags}.
Unfortunately, using all order types on 10 points is beyond our computational resources. 
We used CSDP~\cite{Borchers1999} to numerically solve the resulting semidefinite programs and SageMath~\cite{sagemath} to convert the numerical solutions to exact arithmetic. 
In our formulation, once the number of order types exceeds 200000,  the memory requirement of CSDP reaches hundreds of GB of RAM on one computing node. 
Each result in \Cref{thm:flags} took about two months on a machine with a 32-core AMD EPYC 7502 processor and 512GB of RAM.
We remark that we also calculated a lower bound for $c_4$ and obtained  $c_4\geq 0.37973$, which is worse than the best known lower bound in \Cref{thm:c4}.

We also used flag algebras to obtain lower bounds on $\mu_5(n)$ for small values of $n$.
We used an approach based on taking limits of blow-ups, developed for computing bounds on small Ramsey numbers~\cite{lidický2024smallramseynumbersbooks,Lidick2021, Lidick2026}.
Applying the same technique to convex 4-gons did not improve any known lower bounds. 
For convex 5-gons, lower bounds for $n\leq 16$ were computed using SAT solvers in~\cite{2024SuMaHeMa}.
Although flag algebras seem to obtain weaker bounds compared to those obtained by SAT solvers, flag algebras enable us to provide bounds for larger values of $n$. 
The results for $n\leq 40$ are in \Cref{tab:flags}.

When modeling finite problems, the number of configurations increases.
We used flags of order 8, which needed 27927 configurations and MOSEK to obtain the bounds.

\begin{table}[htpb]
\centering
\footnotesize
\setlength{\tabcolsep}{3.75pt}

\centering
\begin{tabular}{rrrr|rrrr|rrrr}
\toprule
\multicolumn{1}{c}{$n$} &
\multicolumn{1}{c}{SAT} &
\multicolumn{1}{c}{Flag algebras} & 
\multicolumn{1}{c|}{Upper} &
\multicolumn{1}{c}{$n$} &
\multicolumn{1}{c}{SAT} &
\multicolumn{1}{c}{Flag algebras} & 
\multicolumn{1}{c|}{Upper} &
\multicolumn{1}{c}{$n$} &
\multicolumn{1}{c}{SAT} &
\multicolumn{1}{c}{Flag algebras} & 
\multicolumn{1}{c}{Upper}
\\
\midrule
10 & 2   & 2     & 2      & 
20 &     & 477   & 504    &
30 &     & 5785  & 6006  \\

11 & 7   & 5     & 7      & 
21 &     & 654   & 714    &
31 &     & 7007  & 7371  \\

12 & 12  & 11     & 12     & 
22 &     & 880   & 924    &
32 &     & 8427  & 8736  \\

13 & 27  & 21    & 27     & 
23 &     & 1163   & 1254  &
33 &     & 10067  & 10556 \\

14 & 42  & 38    & 42     & 
24 &     & 1514  & 1584  &
34 &     & 11953 & 12376 \\

15 & 77  & 65    & 77     & 
25 &     & 1945  & 2079  &
35 &     & 14110 & 14756 \\

16 & 112 & 104    & 112    & 
26 &     & 2469  & 2574  &
36 &     & 16567 & 17136 \\

17 &     & 160   & 182    & 
27 &     & 3098  & 3289  &
37 &     & 19353 & 20196 \\

18 &     & 237   & 252    & 
28 &     & 3849  & 4004  &
38 &     & 22502 & 23256 \\

19 &     & 340   & 378    & 
29 &     & 4739  & 5005  &
39 &     & 26047 & 27132 \\
\bottomrule
\end{tabular}
\caption{
Lower bounds on the number of convex $5$-gons on $n$ points.
The SAT bounds are from~\cite{2024SuMaHeMa} and the flag algebras bounds are ours.
The last column is the known upper bounds. 
}\label{tab:flags}
\end{table}

\begin{figure}[htpb]
\centering
\begin{tikzpicture}[x=0.00072cm,y=0.00072cm]

\path[use as bounding box] (-10600,-10600) rectangle (10600,10600);

\fill[sectoryellow,opacity=0.16]
    (0,0) -- (9833,0)
    arc[start angle=0,end angle=72,radius=9833] -- cycle;

\draw[clusterblue,opacity=0.30,line width=0.4pt]
    (7682,0) -- (2374,7306) -- (-6215,4515) -- (-6215,-4515) -- (2374,-7306) -- cycle;
\draw[clusterred,opacity=0.30,line width=0.4pt]
    (1234,2095) -- (-1612,1821) -- (-2230,-971) -- (234,-2421) -- (2375,-525) -- cycle;

\draw[gray!45,dashed,line width=0.35pt] (0,0) -- (9833,0);
\draw[gray!45,dashed,line width=0.35pt] (0,0) -- (3039,9352);
\draw[gray!45,dashed,line width=0.35pt] (0,0) -- (-7955,5780);
\draw[gray!45,dashed,line width=0.35pt] (0,0) -- (-7955,-5780);
\draw[gray!45,dashed,line width=0.35pt] (0,0) -- (3039,-9352);

\draw[black,dashed,line width=0.4pt]
    (9672,-647) -- (5692,647);
\node[font=\scriptsize] at (9900,-810) {$\ell_1$};

\draw[clusterblue,line width=1.4pt,line cap=round]
plot coordinates {
(9191,276) (9054,203) (8919,139) (8788,83) (8659,37)
(8533,-1) (8411,-29) (8291,-49) (8173,-60) (8059,-62)
(7948,-56) (7839,-40) (7734,-16) (7631,18) (7531,60)
(7434,111) (7340,171) (7249,240) (7161,318) (7075,404)
(6993,500) (6913,604) (6836,717) (6762,840) (6691,971)
(6623,1110)
};

\fill (7682,0) circle[radius=55];
\node[font=\small] at (7543,-428) {$q_1$};
\node[font=\scriptsize] at (7821,428) {$-$};

\draw[black,dashed,line width=0.4pt]
    (3604,8999) -- (1144,5613);
\node[font=\scriptsize] at (3850,9160) {$\ell_2$};

\draw[clusterblue,line width=1.4pt,line cap=round]
plot coordinates {
(2578,8827) (2605,8673) (2624,8526) (2636,8384) (2641,8247)
(2638,8116) (2627,7990) (2609,7870) (2583,7755) (2550,7645)
(2509,7542) (2461,7443) (2405,7350) (2341,7263) (2270,7181)
(2192,7105) (2106,7034) (2012,6968) (1911,6908) (1802,6854)
(1686,6805) (1562,6761) (1430,6723) (1291,6691) (1145,6664)
(991,6642)
};

\fill (2374,7306) circle[radius=55];
\node[font=\small] at (2738,7041) {$q_2$};
\node[font=\scriptsize] at (2010,7571) {$+$};

\draw[black,dashed,line width=0.4pt]
    (-7445,6208) -- (-4985,2822);
\node[font=\scriptsize] at (-7710,6370) {$\ell_3$};

\draw[clusterblue,line width=1.4pt,line cap=round]
plot coordinates {
(-7598,5179) (-7444,5157) (-7298,5130) (-7159,5098)
(-7027,5060) (-6903,5016) (-6787,4967) (-6678,4913)
(-6577,4853) (-6483,4787) (-6397,4716) (-6319,4640)
(-6248,4558) (-6184,4471) (-6128,4378) (-6080,4279)
(-6039,4176) (-6006,4066) (-5980,3951) (-5962,3831)
(-5951,3705) (-5948,3574) (-5953,3437) (-5965,3295)
(-5984,3148) (-6011,2994)
};

\fill (-6215,4515) circle[radius=55];
\node[font=\small] at (-5851,4779) {$q_3$};
\node[font=\scriptsize] at (-6579,4251) {$+$};

\draw[black,dashed,line width=0.4pt]
    (-8205,-5162) -- (-4225,-3868);
\node[font=\scriptsize] at (-8450,-5320) {$\ell_4$};

\draw[clusterblue,line width=1.4pt,line cap=round]
plot coordinates {
(-7274,-5626) (-7206,-5486) (-7135,-5355) (-7061,-5233)
(-6984,-5119) (-6904,-5015) (-6822,-4919) (-6736,-4833)
(-6648,-4755) (-6557,-4686) (-6463,-4626) (-6366,-4575)
(-6266,-4533) (-6163,-4499) (-6058,-4475) (-5949,-4459)
(-5838,-4453) (-5724,-4455) (-5606,-4466) (-5486,-4486)
(-5364,-4514) (-5238,-4552) (-5109,-4598) (-4978,-4654)
(-4843,-4718) (-4706,-4791)
};

\fill (-6215,-4515) circle[radius=55];
\node[font=\small] at (-6354,-4087) {$q_4$};
\node[font=\scriptsize] at (-6076,-4943) {$-$};

\draw[black,dashed,line width=0.4pt]
    (2374,-9398) -- (2374,-5214);
\node[font=\scriptsize] at (2630,-9570) {$\ell_5$};

\draw[clusterblue,line width=1.4pt,line cap=round]
plot coordinates {
(3103,-8656) (2991,-8548) (2888,-8440) (2795,-8332)
(2711,-8224) (2636,-8116) (2571,-8008) (2515,-7900)
(2468,-7792) (2431,-7684) (2403,-7576) (2385,-7468)
(2375,-7360) (2375,-7252) (2384,-7144) (2403,-7036)
(2431,-6928) (2468,-6820) (2515,-6712) (2571,-6604)
(2636,-6496) (2711,-6388) (2795,-6280) (2888,-6172)
(2991,-6064) (3103,-5956)
};

\fill (2374,-7306) circle[radius=55];
\node[font=\small] at (1924,-7306) {$q_5$};
\node[font=\scriptsize] at (2824,-7306) {$-$};

\draw[black,dashed,line width=0.4pt]
    (333,1296) -- (2135,2894);
\node[font=\scriptsize] at (2360,3070) {$\ell_6$};

\draw[clusterred,line width=1.4pt,line cap=round]
plot coordinates {
(492,1760) (563,1774) (632,1789) (699,1808) (764,1828)
(827,1851) (888,1876) (947,1903) (1004,1933) (1059,1965)
(1111,1999) (1162,2036) (1210,2075) (1257,2116)
(1301,2159) (1344,2205) (1384,2254) (1423,2304)
(1459,2357) (1493,2412) (1525,2469) (1555,2529)
(1583,2591) (1609,2656) (1633,2722) (1655,2791)
};

\fill (1234,2095) circle[radius=55];
\node[font=\small] at (1533,1758) {$q_6$};
\node[font=\scriptsize] at (935,2432) {$+$};

\draw[black,dashed,line width=0.4pt]
    (-1130,717) -- (-2094,2925);
\node[font=\scriptsize] at (-2320,3090) {$\ell_7$};

\draw[clusterred,line width=1.4pt,line cap=round]
plot coordinates {
(-1523,1012) (-1514,1084) (-1507,1154) (-1504,1224)
(-1503,1292) (-1505,1359) (-1510,1424) (-1518,1489)
(-1529,1552) (-1542,1614) (-1559,1675) (-1578,1734)
(-1600,1792) (-1625,1849) (-1652,1905) (-1683,1960)
(-1716,2013) (-1753,2065) (-1792,2116) (-1833,2165)
(-1878,2214) (-1926,2261) (-1976,2307) (-2029,2351)
(-2085,2395) (-2144,2437)
};

\fill (-1612,1821) circle[radius=55];
\node[font=\small] at (-1200,2001) {$q_7$};
\node[font=\scriptsize] at (-2024,1641) {$+$};

\draw[black,dashed,line width=0.4pt]
    (-1031,-854) -- (-3429,-1088);
\node[font=\scriptsize] at (-3650,-1230) {$\ell_8$};

\draw[clusterred,line width=1.4pt,line cap=round]
plot coordinates {
(-1433,-1136) (-1499,-1105) (-1564,-1077) (-1629,-1053)
(-1693,-1031) (-1757,-1012) (-1821,-997) (-1885,-984)
(-1949,-975) (-2012,-969) (-2074,-966) (-2137,-965)
(-2199,-968) (-2261,-974) (-2322,-984) (-2384,-996)
(-2445,-1011) (-2505,-1029) (-2566,-1051) (-2626,-1075)
(-2686,-1103) (-2745,-1133) (-2804,-1167) (-2863,-1204)
(-2922,-1244) (-2980,-1287)
};

\fill (-2230,-971) circle[radius=55];
\node[font=\small] at (-2274,-523) {$q_8$};
\node[font=\scriptsize] at (-2186,-1419) {$-$};

\draw[black,dashed,line width=0.4pt]
    (493,-1245) -- (-25,-3597);
\node[font=\scriptsize] at (-250,-3770) {$\ell_9$};

\draw[clusterred,line width=1.4pt,line cap=round]
plot coordinates {
(637,-1714) (588,-1767) (541,-1820) (497,-1874)
(457,-1929) (419,-1984) (385,-2040) (353,-2097)
(325,-2155) (299,-2213) (277,-2271) (257,-2331)
(241,-2391) (228,-2451) (217,-2513) (210,-2575)
(206,-2638) (204,-2701) (206,-2765) (211,-2830)
(218,-2895) (229,-2961) (243,-3028) (260,-3095)
(280,-3163) (303,-3232)
};

\fill (234,-2421) circle[radius=55];
\node[font=\small] at (-205,-2324) {$q_9$};
\node[font=\scriptsize] at (673,-2518) {$-$};

\draw[black,dashed,line width=0.4pt]
    (1336,85) -- (3414,-1135);
\node[font=\scriptsize] at (3640,-1290) {$\ell_{10}$};

\draw[clusterred,line width=1.4pt,line cap=round]
plot coordinates {
(1827,77) (1862,14) (1899,-47) (1936,-105) (1976,-161)
(2017,-214) (2060,-264) (2104,-311) (2150,-356)
(2197,-398) (2246,-438) (2296,-475) (2348,-509)
(2402,-540) (2457,-569) (2514,-595) (2572,-619)
(2632,-640) (2694,-658) (2757,-673) (2821,-686)
(2887,-696) (2955,-704) (3024,-709) (3095,-711)
(3167,-710)
};

\fill (2375,-525) circle[radius=55];
\node[font=\small] at (2147,-913) {$q_{10}$};
\node[font=\scriptsize] at (2603,-137) {$-$};

\draw[centrered,line width=1.1pt]
    (0,0) circle[radius=190];
\foreach \a in {0,72,144,216,288} {
    \draw[centrered,line width=1.1pt]
        (0,0) -- (\a:300);
}

\end{tikzpicture}

\caption{The upper bound construction for $c_6$.
The ten centers $q_1, \ldots, q_{10}$ lie on two pentagonal rings. 
Blue and red arcs represent the outer and inner, respectively, clusters; the arcs are exaggerated for visibility.
The dashed line through $q_i$ is the tangent line $\ell_i$, and the sign is placed on the curvature side. 
The shaded sector indicates the 5-fold symmetry.}
\label{fig:c6}
\end{figure}
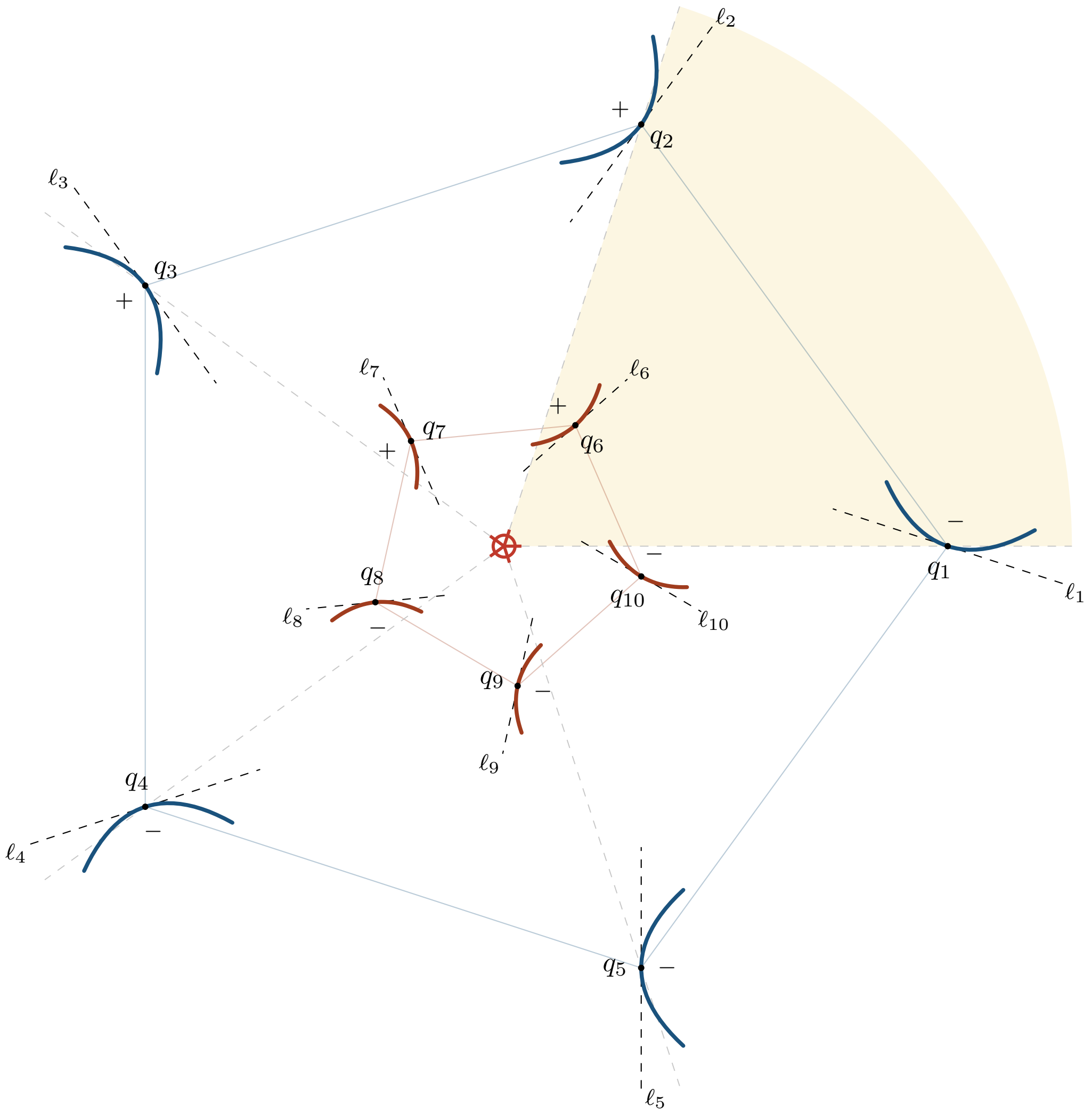

\subsection{An Upper Bound for 6-gons}
\label{subsec:c6upper}

We provide the construction for \Cref{thm:sixupper}, discovered with the assistance of Fable 5.1 Extra. 
The construction is a \emph{blow-up} of ten points (called \emph{centers}) $q_1, \ldots, q_{10}$ with weights $m_i$,  tangent directions ${v_i}$, and curvature signs $\sigma_i$, given in \Cref{tab:c6data}.
Let $R$ denote rotation by $\frac\pi2$.
For a large integer $N$, choose a sufficiently small $\varepsilon>0$ and replace each $q_i$ by a cluster $C_i(\varepsilon)=\left\{
q_i+{v_i}j\varepsilon
+\sigma_iR{v_i}(j\varepsilon)^2:
1\leq j\leq \lfloor m_iN\rfloor
\right\}$ of points. 
Points of $C_i(\varepsilon)$ lie on a short parabolic arc with tangent line $\ell_i$ at $q_i$ in direction $v_i$, curving towards $\sigma_iR{v_i}$; this side of $\ell_i$ is the \emph{curvature side}.
There is a 5-fold symmetry  under $\rho=(1\,2\,3\,4\,5)(6\,7\,8\,9\,10)$;
see \Cref{fig:c6}. 

The \emph{profile} of a set $T$ of six points is $\veca=(\veca_1,\ldots,\veca_{10})$ where $\veca_i=|T\cap C_i(\varepsilon)|$ and let $S^T=\{i:\veca_i>0\}$.
Since $\varepsilon$ is small, whether $T$ is in convex position depends only on $\veca$.
More precisely, $T$ is in convex position if and only if the following three conditions hold:
\begin{enumerate}[label=\textup{(C\arabic*)}, ref=(C\arabic*)]
\item the centers $\{q_i:i\in S^T\}$ are in convex position;
\item if $\veca_i=2$, then all other occupied centers lie on the same side of $\ell_i$;
\item if $\veca_i\geq3$, then all other occupied centers lie on the curvature side of $\ell_i$.
\end{enumerate}
 Write $[a,b]=a_1b_2-a_2b_1$ and define $P_i^*=\{j\neq i:\sigma_i[{v_i},q_j-q_i]>0\}$.
Then \textup{(C3)} is simply
$S^T\setminus\{i\}\subseteq P_i^*$.
Similarly, \textup{(C2)} requires $S^T\setminus\{i\}$ to lie entirely in $P_i^*$ or entirely in $\{1,\ldots,10\}\setminus(P_i^*\cup\{i\})$.
There are $180$ profiles satisfying \textup{(C1)--(C3)}, forming $36$ orbits under $\rho$.
Thus, if $\chi(\veca)$ denotes the indicator that $\veca$ satisfies these conditions, then $c_6\leq\sum_{\veca}\chi(\veca)\binom{6}{\veca_1,\ldots,\veca_{10}}\prod_{i=1}^{10}m_i^{\veca_i}=0.004310420260\ldots$,
proving \Cref{thm:sixupper}.
Relevant rigorous proofs and more details are in Appendix~\ref{app:c6verification}.

\newcolumntype{R}{>{$}r<{$}}

\begin{table}[htpb]
\centering
\scriptsize
\setlength{\tabcolsep}{1.8pt}

\begin{tabular}{
c
c@{}R@{$,\,$}R@{}c
r
c@{}R@{$,\,$}R@{}c
c c
|
c
c@{}R@{$,\,$}R@{}c
r
c@{}R@{$,\,$}R@{}c
c c
}
\toprule
$i$
& \multicolumn{4}{c}{$q_i$}
& $10^{6}m_i$
& \multicolumn{4}{c}{$v_i$}
& $\sigma_i$
& $P_i^*$
&
$i$
& \multicolumn{4}{c}{$q_i$}
& $10^{6}m_i$
& \multicolumn{4}{c}{$v_i$}
& $\sigma_i$
& $P_i^*$ \\
\midrule

$1$
& $($ & 7682 & 0 & $)$
& $148252$
& $($ & -4069 & 1322 & $)$
& $-$
& $\{2,6\}$
&
$6$
& $($ & 1234 & 2095 & $)$
& $51748$
& $($ & 10913 & 9676 & $)$
& $+$
& $\{2,3,7,8\}$ \\

$2$
& $($ & 2374 & 7306 & $)$
& $148252$
& $($ & 12575 & 17306 & $)$
& $+$
& $\{3,7\}$
&
$7$
& $($ & -1612 & 1821 & $)$
& $51748$
& $($ & -5832 & 13369 & $)$
& $+$
& $\{3,4,8,9\}$ \\

$3$
& $($ & -6215 & 4515 & $)$
& $148252$
& $($ & -12574 & 17307 & $)$
& $+$
& $\{4,8\}$
&
$8$
& $($ & -2230 & -971 & $)$
& $51748$
& $($ & 14517 & 1417 & $)$
& $-$
& $\{4,5,9,10\}$ \\

$4$
& $($ & -6215 & -4515 & $)$
& $148252$
& $($ & 6782 & 2203 & $)$
& $-$
& $\{5,9\}$
&
$9$
& $($ & 234 & -2421 & $)$
& $51748$
& $($ & 3140 & 14243 & $)$
& $-$
& $\{1,5,6,10\}$ \\

$5$
& $($ & 2374 & -7306 & $)$
& $148252$
& $($ & 1 & 21393 & $)$
& $-$
& $\{1,10\}$
&
$10$
& $($ & 2375 & -525 & $)$
& $51748$
& $($ & -12577 & 7386 & $)$
& $-$
& $\{1,2,6,7\}$ \\

\bottomrule
\end{tabular}

\caption{Parameters of the construction for the upper bound on $c_6$.
The weights satisfy $\sum_i m_i=1$ and $P_i^*$ consists of the centers
on the curvature side of $\ell_i$.}
\label{tab:c6data}
\end{table}

\bibliography{reference}

\section*{AI Statement}

LLMs and LLM-based AI tools were used in this work to assist in discovering mathematical constructions. 
Specifically, we employed \texttt{AlphaEvolve} and \texttt{OpenEvolve}, with \texttt{gpt-oss-20b} as the underlying LLM for \texttt{OpenEvolve}, as evolutionary coding agents to generate and evolve code for obtaining mathematical constructions in Sections~\ref{sec:results_openevolve} and~\ref{sec:results_alphaevolve}. 
GPT-6 Astra Extra High and Fable 5.1 Extra were used in the discovery process of  the construction in Figure~\ref{fig:c6}. 
These tools were used as part of the computational exploration process. 
The authors reviewed and evaluated the generated code and the resulting mathematical constructions, and take full responsibility for the correctness, integrity, originality, and presentation of all results reported in this paper.

\appendix

\section{Appendix for the OpenEvolve Experiments}\label{appx:openevolve}

We first served \texttt{gpt-oss-20b}\footnote{\url{https://huggingface.co/openai/gpt-oss-20b}} as the background LLM model using vLLM version 0.13.0. 
The vLLM configuration file is provided in the Supplementary Material under directory \texttt{/openevolve/vllm\_setting}.

We used \texttt{OpenEvolve} version 0.2.25. 
The \texttt{OpenEvolve} configuration file, which includes the prompt for problem solving described in Section~\ref{subsec:prompt_initial_program}, is provided in the Supplementary Material in \texttt{/openevolve/config.yaml}. 
Together with this prompt, the required initial program in Algorithm~\ref{alg:initial_placement} is provided in \texttt{/openevolve/initial\_program.py}. 
The required evaluator in Algorithm~\ref{alg:evaluation} is implemented in \texttt{/openevolve/evaluator.py}.

Based on this setup, the code successfully generated by \texttt{OpenEvolve}, as described in Section~\ref{subsec:results_openevolve}, is provided separately for each value of $n$ in the directory \texttt{/openevolve/best\_programs}. 
Running these programs produces the point sets in Figures~\ref{fig:placements_34_44} and~\ref{fig:placements}. 
These point sets are also stored as NumPy files in the directory \texttt{/openevolve/point\_sets}. 
The same directory also contains \texttt{counting.py}, which was used for the final verification of the number of collinear triples and the rectilinear crossing number.

\section{Appendix for the AlphaEvolve Experiments}\label{appx:alphaevolve}

The same prompt template was used for every value of $n$. 
Only the number of points and the reference bound were changed. Below is the exact prompt used for the case $n=88$. 

\begin{tcblisting}{
    listing only,
    breakable,
    listing options={
       basicstyle=\ttfamily\footnotesize
,
        breaklines=true,
        breakatwhitespace=true,
        columns=fullflexible,
        keepspaces=true,
        showstringspaces=false
    }
}
The rectilinear crossing number of a graph is the minimum number of crossings in a straight-line drawing of the graph in the plane. Your objective is to minimize the crossings for the complete graph with 88 vertices ($K_{88}$).

Mathematical Insight:
In a straight-line drawing of $K_n$, a crossing is formed by every set of 4 points that form a convex quadrilateral. The total number of crossings is therefore equal to the number of convex 4-tuples of points.

Function to improve:
`find_best_layout(num_points: int, time_limit: float, starting_points: list) -> np.ndarray`

Requirements:
1. Return a NumPy array of shape (88, 2) containing the (x, y) coordinates of the 88 points.
2. All points should be within the unit square [0, 1] x [0, 1].
3. The points must be in general position (no three points should be exactly collinear).
4. You should use the provided `fast_count_crossings(points)` (which uses an efficient $O(N^3)$ algorithm) inside your search to evaluate candidates.

Scoring:
The evaluate function will calculate the exact number of crossings. Your score will be `-crossings`. The current best-known theoretical value for $N=88$ is around 866947. Let's see if you can approach or beat the current heuristics!

Time Limit:
You have a 550-second window. Use your time wisely-perhaps implement a more advanced metaheuristic like Simulated Annealing, Basin Hopping, or a clever geometric construction that you then perturb.

Go forth and untangle those edges! You've got this!
\end{tcblisting}

\begin{algorithm}[htpb]
\caption{Initial Search Program for a Low-Crossing Point set}
\label{alg:alphaevolve_initial_program}
\begin{algorithmic}[1]
\REQUIRE Number of points $n$, time limit $\tau$, optional starting point set $P^{\mathrm{start}}$
\STATE $t_{\mathrm{end}} \gets \textsc{CurrentTime}()+\tau$

\IF{$P^{\mathrm{start}}$ contains exactly $n$ points}
    \STATE $P \gets P^{\mathrm{start}}$
\ELSE
    \STATE $P \gets \emptyset$
    \FOR{$i=0$ to $n-1$}
        \STATE $\theta_i \gets \frac{2\pi i}{n}$
        \STATE $p_i \gets
        \left(
        0.5+0.4\cos\theta_i,\,
        0.5+0.4\sin\theta_i
        \right)$
        \STATE $P \gets P\cup\{p_i\}$
    \ENDFOR
\ENDIF

\STATE $C \gets \textsc{FastCrossingCount}(P)$
\STATE $P^{\mathrm{best}} \gets P$
\STATE $C^{\mathrm{best}} \gets C$
\STATE $T \gets 1$

\WHILE{$\textsc{CurrentTime}()<t_{\mathrm{end}}$}
    \STATE Choose $i\in\{0,\ldots,n-1\}$ uniformly at random
    \STATE $p_i^{\mathrm{old}} \gets p_i$
    \STATE $\delta \gets 0.05(T+0.01)$
    \STATE Choose $\Delta_x,\Delta_y$ independently and uniformly from $[-\delta,\delta]$
    \STATE $p_i \gets p_i+(\Delta_x,\Delta_y)$
    \STATE Clip each coordinate of $p_i$ to the interval $[0,1]$

    \STATE $C' \gets \textsc{FastCrossingCount}(P)$

    \IF{$C'<C$}
        \STATE $C \gets C'$
        \IF{$C<C^{\mathrm{best}}$}
            \STATE $C^{\mathrm{best}} \gets C$
            \STATE $P^{\mathrm{best}} \gets P$
        \ENDIF
    \ELSE
        \STATE $p_i \gets p_i^{\mathrm{old}}$
    \ENDIF

    \STATE $T \gets 0.9999T$
\ENDWHILE

\RETURN Point set $P^{\mathrm{best}}$
\end{algorithmic}
\end{algorithm}

\begin{algorithm}[htpb]
\caption{Verification and Crossing Count of a Point set}
\label{alg:verify_crossings}
\begin{algorithmic}[1]
\REQUIRE Point set $P=\{p_0,\ldots,p_{n-1}\}$

\FOR{$i=0$ to $n-1$}
    \FOR{$j=i+1$ to $n-1$}
        \IF{$\|p_i-p_j\|^2<10^{-18}$}
            \RETURN $(10^9-1,\mathrm{false})$
        \ENDIF
    \ENDFOR
\ENDFOR

\FOR{$i=0$ to $n-1$}
    \FOR{$j=i+1$ to $n-1$}
        \FOR{$k=j+1$ to $n-1$}
            \STATE $A \gets
            \left|
            x_i(y_j-y_k)
            +x_j(y_k-y_i)
            +x_k(y_i-y_j)
            \right|$
            \IF{$A<10^{-12}$}
                \RETURN $(10^9-1,\mathrm{false})$
            \ENDIF
        \ENDFOR
    \ENDFOR
\ENDFOR

\STATE $S \gets 0$
\FOR{$i=0$ to $n-1$}
    \FOR{$j=i+1$ to $n-1$}
        \STATE $E_{ij} \gets 0$
        \FOR{$k=0$ to $n-1$}
            \IF{$k\neq i$, $k\neq j$, and $p_k$ lies on the positive side of the oriented line $p_ip_j$}
                \STATE $E_{ij} \gets E_{ij}+1$
            \ENDIF
        \ENDFOR
        \STATE $S \gets S+E_{ij}(n-2-E_{ij})$
    \ENDFOR
\ENDFOR

\STATE $C(P) \gets 3{n\choose 4}-S$
\RETURN $(C(P),\mathrm{true})$
\end{algorithmic}
\end{algorithm}

\begin{algorithm}[htpb]
\caption{Evaluator for an AlphaEvolve Candidate Program}
\label{alg:alphaevolve_evaluator}
\begin{algorithmic}[1]
\REQUIRE Candidate program, number of points $n$, time limit $\tau$, parent point set $P^{\mathrm{parent}}$

\STATE $P \gets
\textsc{FindBestLayout}(n,\tau,P^{\mathrm{parent}})$

\STATE $(C(P),V) \gets \textsc{VerifyAndCountCrossings}(P)$

\IF{$V=\mathrm{false}$}
    \STATE $S(P) \gets -10^9$
\ELSE
    \STATE $S(P) \gets -C(P)$
\ENDIF

\STATE Store $P$ and $C(P)$ as artifacts
\RETURN Score $S(P)$ and artifacts
\end{algorithmic}
\end{algorithm}

The initial program and evaluator used in \texttt{AlphaEvolve}, as described in Sections~\ref{subsec:alpha_initial_program} and~\ref{subsec:alpha_evaluator}, are provided in the Supplementary Material under the \texttt{/alphaevolve} directory as \texttt{init\_program.py} and \texttt{evaluator.py}, respectively.
The pseudocode for these algorithms are also provided in Algorithms~\ref{alg:alphaevolve_initial_program} and~\ref{alg:verify_crossings}.

For the representative successful cases, namely  $n\in\{44,96,99\}$, in our experiments, the \texttt{AlphaEvolve}-generated programs that produced the improved point sets are provided in the \texttt{/alphaevolve/best\_programs} directory. 
Note that the generated programs use the output point set of the parent program as a seed, so in order to reproduce the result, one would need all ancestor programs and their output point sets. 

Finally, the point sets for all successful cases reported in Table~\ref{table:newRCN} are provided as NumPy files in the \texttt{/alphaevolve/point\_sets} directory, together with \texttt{counting.py}, which was used to verify the numbers of collinear triples and the rectilinear crossing numbers.

\section{Verification of the Upper Bound Construction for $c_6$}
\label{app:c6verification}

We first verify that the upper bound construction is in general position for sufficiently small $\varepsilon$. 
We then characterize the sets with 6 points that form convex $6$-gons  in terms of their profiles and use this characterization to
compute an upper bound on $c_6$. 

The following definitions are mostly from \Cref{subsec:c6upper}.
For a fixed positive integer $N$, let $n_i=\lfloor m_iN\rfloor$ and $p_i(t)=q_i+v_it+\sigma_iRv_it^2$,
where $R$ denotes rotation by $\frac{\pi}{2}$. 
Thus $C_i(\varepsilon)=\{p_i(j\varepsilon):j\in\{1, \ldots, n_i\}\}$.
Its \emph{curvature side} is the side containing $q_i+\sigma_iRv_i$, equivalently the side on which
$\sigma_i[v_i,x-q_i]>0$.
Also, $\ell_i$ is the line through $q_i$ in direction $v_i$.
Recall that $[a,b]=a_1b_2-a_2b_1$ for vectors $a,b\in\mathbb R^2$, and $P_i^*=
\{j\neq i:\sigma_i[v_i,q_j-q_i]>0\}$.
Let $P_N(\varepsilon):=\bigcup_{i=1}^{10}C_i(\varepsilon)$.

For a point set $Q$, let $\CH(Q)$ denote its convex hull.

\subsection{General position}
\label{app:c6generalposition}

We will use the following properties of the determinant:
\begin{enumerate}[label=\textup{(D\arabic*)}, ref=(D\arabic*)]
    \item\label{item:c6-gp-centers}
    for points $x,y,z$: $[y-x,z-x]=0$ if and only if $x,y,z$ are collinear. 
    \item\label{item:c6-gp-tangent}
    a point $x$ and a direction vector $v$: $[v,x-q]=0$ if and only if $x$ lies on the line through $q$ in direction $v$. 
\end{enumerate}

For distinct $i,j, k$, the parameters in \Cref{tab:c6data} satisfy $[q_j-q_i,q_k-q_i]\neq0$ and $[v_i,q_j-q_i]\neq0$. 
In particular, no three centers are collinear, and $q_j$ does not lie on $\ell_i$ if $j\neq i$.

\begin{lemma}
\label{lem:c6-general-position}
For every $N$, there exists $\varepsilon_{\mathrm{gp}}(N)>0$
such that, for every
$\varepsilon\in(0, \varepsilon_{\mathrm{gp}}(N))$, the point set $P_N(\varepsilon)$ is in general position.
\end{lemma}
\begin{proof}
Consider three distinct points of $P_N(\varepsilon)$. 
If the three are in the same cluster, then they cannot be collinear since each cluster is a parabola. 
There are two other cases. 

Assume two points belong to $C_i(\varepsilon)$ and the third belongs to $C_j(\varepsilon)$ for  $i\neq j$, so the three points are $p_i(t_r), p_i(t_s), p_j(u)$, where $t_r\neq t_s$. 
We have $p_i(t_s)-p_i(t_r)=(t_s-t_r)\bigl(v_i+\sigma_iRv_i(t_r+t_s)\bigr)$.
Since $N$ is fixed, $t_r,t_s,u\to0$  as $\varepsilon\to0$. 
Therefore
$\frac{[p_i(t_s)-p_i(t_r),\,p_j(u)-p_i(t_r)]}{t_s-t_r}
\to
[v_i,q_j-q_i]$,
which is nonzero by \ref{item:c6-gp-tangent}. 
Hence these three points are not collinear for all sufficiently small $\varepsilon$.

Assume the three points belong to three distinct clusters $C_i(\varepsilon)$, $C_j(\varepsilon)$, $C_k(\varepsilon)$, so the points are $p_i(t_i), p_j(t_j), p_k(t_k)$.
Then $[p_j(t_j)-p_i(t_i),\,p_k(t_k)-p_i(t_i)]
\to
[q_j-q_i,q_k-q_i]$,
which is nonzero by \ref{item:c6-gp-centers}. 
Thus these three points are also not collinear for all sufficiently small $\varepsilon$.

\end{proof}

\subsection{Convexity of profiles}
\label{app:c6profiles}

For a set $T$ of six points in $P_N(\varepsilon)$, let
$a_i=|T\cap C_i(\varepsilon)|$ and $S=\{i:a_i>0\}$, so $a=(a_1,\ldots,a_{10})$ is the \emph{profile} of $T$; 
we suppress the superscript $T$ used in \Cref{subsec:c6upper}.
The points $\{q_i:i\in S\}$ are the \emph{occupied centers}, and the clusters $C_i(\varepsilon)$ with $i\in S$ are the \emph{occupied clusters}. 

\begin{lemma}
\label{lem:c6profile}
For every $N$, there exists $\varepsilon_0(N)>0$ such that, for
every $\varepsilon\in(0,\varepsilon_0(N))$ and every $T\subseteq P_N(\varepsilon)$ of size $6$, the points in $T$ are in convex position if and only if the following conditions hold:
\begin{enumerate}[label=\textup{(C\arabic*)}, ref=(C\arabic*)]
\item
the occupied centers are in convex position;

\item
if $a_i=2$, then all occupied centers other than $q_i$ lie on
the same side of $\ell_i$;

\item
if $a_i\geq3$, then
$\sigma_i[v_i,q_j-q_i]>0$ for every $j\in S\setminus\{i\}$.
\end{enumerate}
\end{lemma}

\begin{proof}
Fix $N$. We may assume
$\varepsilon\in(0, \varepsilon_{\mathrm{gp}}(N))$
by \Cref{lem:c6-general-position}.

Suppose first that $T$ is in convex position.
We claim that the occupied centers are also in convex position.
Otherwise, since no three centers are collinear, some occupied center
$q_i$ lies strictly inside the convex hull of the other occupied
centers.
Since each cluster $C_j(\varepsilon)$ converges to $q_j$ as $\varepsilon\to0$, for sufficiently small $\varepsilon$, every point in $T\cap C_i(\varepsilon)$ lies strictly inside $\CH(T\setminus C_i(\varepsilon))$.
This contradicts the assumption that $T$ is in convex position.
Hence \textup{(C1)} holds.

Now, consider an occupied cluster $C_i(\varepsilon)$ with $a_i\geq2$.
We will show that the points in $T\cap C_i(\varepsilon)$ occur consecutively on the boundary of $\CH(T)$.
By \textup{(C1)}, the occupied center $q_i$ is a vertex of the convex hull of the occupied centers.
Hence there exists a line strictly separating $q_i$ from all the other occupied centers.
For sufficiently small $\varepsilon$, the same line separates all points in $T\cap C_i(\varepsilon)$ from all points in $T\setminus C_i(\varepsilon)$.
Since $T$ is in convex position, the points in $T\cap C_i(\varepsilon)$ are consecutive in a cyclic order of the boundary of $\CH(T)$. 
If $a_i\geq3$, then we also need the order of the points in $T\cap C_i(\varepsilon)$. 
For $t_1<t_2<t_3$, we obtain 
$[p_i(t_2)-p_i(t_1),p_i(t_3)-p_i(t_1)]=\sigma_i\lVert v_i\rVert^2(t_2-t_1)(t_3-t_1)(t_3-t_2)$.
Thus, this determinant has the same nonzero sign for every
$t_1<t_2<t_3$, so the points in $T\cap C_i(\varepsilon)$ occur in
either increasing or decreasing order of their parameter $t$.

Choose two consecutive points $p_i(t_r),p_i(t_s)\in T\cap C_i(\varepsilon)$ with $t_r<t_s$.
By the preceding observations, the two points are consecutive vertices of $\CH(T)$ and hence determine a boundary edge.
Therefore all other points of $T$ lie on the same side of the line through them.
Moreover,
$\frac{p_i(t_s)-p_i(t_r)}{t_s-t_r}
=v_i+\sigma_iRv_i(t_r+t_s)\to v_i$ as $\varepsilon\to0$.
Hence the line through $p_i(t_r)$ and $p_i(t_s)$ converges to the tangent line $\ell_i$.
Since every point in $T\cap C_j(\varepsilon)$ converges to $q_j$ and $[v_i,q_j-q_i]\neq0$ for $j\neq i$, all occupied centers other than $q_i$ lie on the same side of $\ell_i$.
When $a_i=2$, this proves \textup{(C2)}.

When $a_i\geq3$, it remains to determine which side of $\ell_i$ contains the other occupied centers.
Let $p_i(t)$ be another point of $T\cap C_i(\varepsilon)$.
Since $p_i(t_r)$ and $p_i(t_s)$ are consecutive, either $t<t_r$ or $t>t_s$, and hence $(t-t_r)(t-t_s)>0$.
Thus, $[p_i(t_s)-p_i(t_r),p_i(t)-p_i(t_r)]=\sigma_i\lVert v_i\rVert^2
(t_s-t_r)(t-t_r)(t-t_s)$,
and therefore
$\sigma_i[p_i(t_s)-p_i(t_r),p_i(t)-p_i(t_r)]>0$.

Thus all remaining points of $T\cap C_i(\varepsilon)$ lie on the same side of this boundary edge.
Since the edge is a boundary edge of $\CH(T)$, all points in the other occupied clusters lie on this same side.
Consequently, for every $j\in S\setminus\{i\}$ and every
$p_j(u)\in T\cap C_j(\varepsilon)$,
$\sigma_i[p_i(t_s)-p_i(t_r),p_j(u)-p_i(t_r)]>0$.
Dividing by $t_s-t_r>0$ and letting $\varepsilon\to0$ gives
$\sigma_i[v_i,q_j-q_i]\geq0$.
Since $[v_i,q_j-q_i]\neq0$, we conclude that $\sigma_i[v_i,q_j-q_i]>0$ for every $j\in S\setminus\{i\}$.
This proves \textup{(C3)}.

\bigskip

Conversely, suppose that \textup{(C1)--(C3)} hold.
We show that every point of $T$ is a vertex of $\CH(T)$.

Suppose $a_i=1$.
By \textup{(C1)}, the occupied center $q_i$ is a vertex of the convex hull of the occupied centers.
Hence there exists a line  separating $q_i$ from all other occupied centers.
For sufficiently small $\varepsilon$, the same line separates the unique point in $T\cap C_i(\varepsilon)$ from all points in $T\setminus C_i(\varepsilon)$.
Therefore this point is a vertex of $\CH(T)$.

Now suppose $a_i=2$.
By \textup{(C2)}, all other occupied centers lie on the same side of $\ell_i$.
Let $p_i(t_r), p_i(t_s)\in T\cap C_i(\varepsilon)$, where $t_r<t_s$.
Since $\frac{p_i(t_s)-p_i(t_r)}{t_s-t_r}=v_i+\sigma_iRv_i(t_r+t_s)\to v_i$
as $\varepsilon\to0$, the line through these two points converges to $\ell_i$.
Note that every point in $T\cap C_j(\varepsilon)$ converges to $q_j$.
Hence, for sufficiently small $\varepsilon$, all points in
$T\setminus C_i(\varepsilon)$ lie on the same side of the line through $p_i(t_r)$ and $p_i(t_s)$.
Thus their segment is a boundary edge of $\CH(T)$, so both points are vertices.

Finally suppose $a_i\geq3$.
By \textup{(C3)},
$\sigma_i[v_i,q_j-q_i]>0$ for every $j\in S\setminus\{i\}$.
Let $t_r<t_s$ be the parameters of two consecutive points in $T\cap C_i(\varepsilon)$.
For every other parameter $t$ of a point in $T\cap C_i(\varepsilon)$, either $t<t_r$ or $t>t_s$, so
$(t-t_r)(t-t_s)>0$.
As before,
$[p_i(t_s)-p_i(t_r),p_i(t)-p_i(t_r)]
=\sigma_i\lVert v_i\rVert^2
(t_s-t_r)(t-t_r)(t-t_s)$,
and hence
$\sigma_i[p_i(t_s)-p_i(t_r),p_i(t)-p_i(t_r)]>0$.
Thus all other points in $T\cap C_i(\varepsilon)$ lie on the same side of the line through $p_i(t_r)$ and $p_i(t_s)$.

For every $j\in S\setminus\{i\}$ and every $p_j(u)\in T\cap C_j(\varepsilon)$, we have
$\frac{[p_i(t_s)-p_i(t_r),p_j(u)-p_i(t_r)]}{t_s-t_r}\to [v_i,q_j-q_i]$ as $\varepsilon\to0$.
By \textup{(C3)}, for sufficiently small $\varepsilon$,
$\sigma_i[p_i(t_s)-p_i(t_r),p_j(u)-p_i(t_r)]>0$.
Therefore every point of $T$ other than $p_i(t_r)$ and $p_i(t_s)$ lies on the same side of the line through them.
Hence the segment joining $p_i(t_r)$ and $p_i(t_s)$ is a boundary edge of $\CH(T)$.
The same argument applies to every pair of parameters of consecutive points in $T\cap C_i(\varepsilon)$.
Therefore every point in $T\cap C_i(\varepsilon)$ is a vertex of $\CH(T)$.

Applying the argument to every occupied cluster shows that every point of $T$ is a vertex of $\CH(T)$.
Hence $T$ is in convex position.
\end{proof}

\subsection{Enumeration of the profiles}
\label{app:c6enumeration}

For $a_i\geq3$, condition \textup{(C3)} is equivalent to
$S\setminus\{i\}\subseteq P_i^*$.
For $a_i=2$, condition \textup{(C2)} is equivalent to requiring $S\setminus\{i\}$ to lie  entirely on one side of $\ell_i$, that is, either $S\setminus\{i\}\subseteq P_i^*$ or
$S\setminus\{i\}\subseteq\{1,\ldots,10\}\setminus(P_i^*\cup\{i\})$.

We enumerate all profiles
$a=(a_1,\ldots,a_{10})$
with $a_1+\cdots+a_{10}=6$ and $a_i\geq0$.
There are $\binom{15}{9}=5005$ such profiles. 
For each profile, with $S=\{i:a_i>0\}$, we test whether:
\begin{enumerate}
\item the occupied centers $\{q_i:i\in S\}$ are in convex position;
\item \textup{(C2)} holds for every $i$ with $a_i=2$;
\item $S\setminus\{i\}\subseteq P_i^*$ for every $i$ with $a_i\geq3$.
\end{enumerate}
Each test is determined by signs of the determinants of the parameters  in \Cref{tab:c6data}, so the enumeration is exact.

Exactly $180$ profiles satisfy all three conditions.
Moreover, the order type of the centers and the sets $P_i^*$ are
invariant under the permutation $\rho$; recall that $\rho=(1\,2\,3\,4\,5)(6\,7\,8\,9\,10)$.
Thus $\rho$ preserves the set of surviving profiles.
Since a profile of total weight $6$ cannot be fixed by $\rho$, every orbit has size $5$, and the $180$ surviving profiles form $36$ orbits.
For a surviving profile $a$, its contribution to the asymptotic density is $\binom{6}{a_1,\ldots,a_{10}}\prod_{i=1}^{10}m_i^{a_i}=\frac{6!}{\prod_i a_i!}
\prod_{i=1}^{10}m_i^{a_i}$.

We group the surviving profiles according to their multiplicity type.
The second column of \Cref{tab:c6profiles} gives the common multinomial
coefficient $6!/\prod_i a_i!$ for profiles of that type, and the last
column gives the sum of their contributions.

\begin{table}[htpb]
\centering
\footnotesize
\setlength{\tabcolsep}{6pt}
\begin{tabular}{lrrr}
\hline
Profile type & Coefficient & Number & Contribution \\
\hline
$3+2+1$       & $60$  & $40$ & $0.001397071567$ \\[2pt]
$4+2$         & $15$  & $30$ & $0.000919816909$ \\[2pt]
$4+1+1$       & $30$  & $35$ & $0.000615417905$ \\[2pt]
$2+2+1+1$     & $180$ & $15$ & $0.000597731370$ \\[2pt]
$5+1$         & $6$   & $30$ & $0.000434141784$ \\[2pt]
$3+1+1+1$     & $120$ & $15$ & $0.000222136389$ \\[2pt]
$2+2+2$       & $90$  & $5$  & $0.000070923133$ \\[2pt]
$6$           & $1$   & $10$ & $0.000053181203$ \\
\hline
\multicolumn{2}{l}{Total}
& $180$ & $0.004310420260$ \\
\hline
\end{tabular}
\caption{The $180$ profiles satisfying \textup{(C1)--(C3)}, grouped by
multiplicity type. The coefficient is $6!/\prod_i a_i!$. The
contributions are computed from the rational weights in
\Cref{tab:c6data}; decimal values are shown for readability.}
\label{tab:c6profiles}
\end{table}

\subsection{Asymptotic density}
\label{app:c6density}

We now complete the proof of \Cref{thm:sixupper}.
For each $N$, let $n_i=\lfloor m_iN\rfloor$ and $M_N=\sum_{i=1}^{10}n_i$.
Since $\sum_{i=1}^{10}m_i=1$, we have $M_N=N+\mcO(1)$.
Choose $\varepsilon_N\in(0, 
\min\{\varepsilon_{\mathrm{gp}}(N),\varepsilon_0(N)\})$, and set $P_N:=P_N(\varepsilon_N)$.
By \Cref{lem:c6-general-position} $P_N$ is in general position, and
\Cref{lem:c6profile} determines exactly which six points of 
$P_N$ are in convex position.

Let $\chi(a)$ be the indicator that the profile $a=(a_1,\ldots,a_{10})$ satisfies \textup{(C1)--(C3)}.
The number $X_N$ of convex $6$-gons in $P_N$ is therefore $X_N=\sum_{a}
\chi(a)\prod_{i=1}^{10}\binom{n_i}{a_i}$,
where the sum is over all profiles with $a_1+\cdots+a_{10}=6$.
For each fixed profile,
$\prod_{i=1}^{10}\binom{n_i}{a_i}
=N^6\frac{\prod_{i=1}^{10}m_i^{a_i}}
     {\prod_{i=1}^{10}a_i!}
+\mcO(N^5)$.
Since there are only $5005$ profiles, $X_N=N^6\sum_{a}\chi(a)
\frac{\prod_{i=1}^{10}m_i^{a_i}}
     {\prod_{i=1}^{10}a_i!}
+\mcO(N^5)$.
Also,
$\binom{M_N}{6}=
\frac{N^6}{6!}+\mcO(N^5)$.
Hence
$\lim_{N\to\infty}
\frac{X_N}{\binom{M_N}{6}}
=
\sum_{a}
\chi(a)
\binom{6}{a_1,\ldots,a_{10}}
\prod_{i=1}^{10}m_i^{a_i}$.
The weights $m_i$ in \Cref{tab:c6data} are rational, so this sum can be evaluated exactly.
Using the $180$ admissible profiles enumerated in Appendix~\ref{app:c6enumeration}, we obtain
$\sum_{a}
\chi(a)
\binom{6}{a_1,\ldots,a_{10}}
\prod_{i=1}^{10}m_i^{a_i}
=
0.00431042026\ldots$.
Since $M_N\to\infty$ and $r_6(n)\to c_6$, we obtain $r_6(M_N)\to c_6$.
For every $N$, the point set $P_N$ gives $r_6(M_N)\leq
\frac{X_N}{\binom{M_N}{6}}$.
Taking the limit yields
$c_6\leq0.00431042026\ldots
<\sixUpper$,
which proves \Cref{thm:sixupper}.
\end{document}